\documentclass[11pt,a4paper]{article}
\usepackage[T1]{fontenc}
\usepackage{lmodern}
\usepackage[margin=27mm,headheight=15pt,headsep=8mm,footskip=11mm]{geometry}
\usepackage{amsmath,amssymb,amsthm,booktabs,array,mathtools,tabularx,fancyhdr}
\usepackage[numbers,sort&compress]{natbib}
\usepackage{xcolor}
\definecolor{ink}{HTML}{143D5A}
\usepackage[bookmarksdepth=2,colorlinks=true,linkcolor=ink,citecolor=ink,urlcolor=ink]{hyperref}
\hypersetup{pdfauthor={Zehui Shao and Enqiang Zhu},pdftitle={Classification and enumeration of maximum sets of equiangular lines in dimension 18}}
\renewcommand{\arraystretch}{1.13}
\newtheorem{theorem}{Theorem}
\newtheorem{lemma}[theorem]{Lemma}
\newtheorem{proposition}[theorem]{Proposition}
\newtheorem{corollary}[theorem]{Corollary}
\newcommand{\Nm}{N_{\min}}
\newcommand{\RR}{\mathbb R}
\newcommand{\ZZ}{\mathbb Z}
\newcommand{\FF}{\mathbb F}
\newcommand{\rk}{\operatorname{rank}}
\newcommand{\supp}{\mathcal S}
\newcommand{\ip}[2]{\langle #1,#2\rangle}
\newcommand{\disc}{\operatorname{disc}}
\newcommand{\one}{\mathbf 1}

\newcommand{\WX}{W_X}
\newcommand{\MX}{M_X}

\newcommand{\code}[1]{\texttt{\small #1}}
\newcommand{\Fthree}{\mathbb F_3}
\begin{document}
\begin{center}
{\LARGE\bfseries Classification and enumeration of maximum sets\\[3pt]
of equiangular lines in dimension 18\par}
\vspace{13pt}
{\large Zehui Shao\qquad Enqiang Zhu\par}
\vspace{6pt}
{\small Institute of Computing Science and Technology, Guangzhou University\\
Guangzhou 510006, China\\[3pt]
\href{mailto:zshao@gzhu.edu.cn}{\texttt{zshao@gzhu.edu.cn}}\quad
\href{mailto:zhuenqiang@gzhu.edu.cn}{\texttt{zhuenqiang@gzhu.edu.cn}}\par}
\end{center}
\begin{abstract}
\raggedright
We classify all sets of 57 equiangular lines in real dimension 18 and count $5\,417\,780\,033\,592$ isometry classes. Every set arises from a proper edge coloring of $K_{10}$ or a Latin square of order six. Starting from the marked Niemeier sections of Djaljapayan, Liao and Yu, we recover the two constructions and determine when two presentations yield isometric sets. In the Latin square family, an affine plane of order three accounts for 48 presentation orbits that yield only 16 isometry classes. For representatives of squared norm five, the generated lattice has minimum four and exactly 18, 96 or 180 shortest vectors. This proves Martinet's prediction that $N_{\min}(18)=56$. We determine the maximum size of an extension of each system in every higher dimension. Only the sixteen exceptional classes extend beyond 69 lines. Each extends to 84 lines in dimension 20 and to 120 lines in dimension 25, with no larger extension in any dimension.
\end{abstract}
\noindent{\small\textbf{Keywords.} Equiangular lines, lattice minima, Latin squares, edge colorings, switching roots.\par
\par}
\section{Introduction}\label{sec:intro}

There are 57 equiangular lines in real dimension 18, and no set of 58. What does a set attaining the bound look like? Two constructions give sharply different answers. In one, the 57 lines already form a maximal set in every larger space. In the other, every set admits at least one further line. We prove that these constructions exhaust the possibilities, count the resulting configurations up to isometry and determine how far each can be extended. Of more than five trillion isometry classes, just sixteen can occur in an equiangular set of 70 or more lines.

Write $N(d)$ for the largest size of a set of lines through the origin in $\RR^d$ making a common angle. Choosing a unit vector on each line gives a Gram matrix $I+\alpha S$, where $\alpha$ is the common cosine and $S$ is a Seidel matrix. Reversing a vector switches the corresponding row and column. This link between geometry and graphs goes back to van Lint and Seidel~\cite{vLS} and Lemmens and Seidel~\cite{LS}. For each fixed cosine the maximum is known in all sufficiently large dimensions~\cite{JTYZZ}. For cosine $1/5$, the large-dimensional problem is closely related to the geometry of the classical 276 lines in dimension 23~\cite{GoSe,CKLY}. Yoshino~\cite{Yoshino} showed that the 57-line examples of Greaves, Syatriadi and Yatsyna~\cite{GSY} are strongly maximal and hence cannot be embedded in the 276 lines. This raises two different questions. Does the obstruction to embedding persist for all maximum systems in dimension 18? If so, can some of them still be extended outside the classical configuration? We answer both questions affirmatively in Corollary~\ref{cor:noembed} and Theorem~\ref{th:ext}.

The numerical problem in dimension 18 was settled in stages. Sz\"oll\H{o}si~\cite{Sz} constructed 54 lines and Lin and Yu~\cite{LY} constructed 56. Greaves, Syatriadi and Yatsyna~\cite{GSY} found 57 lines and determined $N(17)=48$. On the upper-bound side, restrictions on Seidel spectra and their principal submatrices~\cite{GKMS,Low,GS} led to $N(18)\le59$. In their recent preprint, Djaljapayan, Liao and Yu~\cite[Theorem 3.1]{DLY} proved that $N(18)=57$ and that every system attaining the bound spans $\RR^{18}$ and has cosine $1/5$. Their proof places the lines in sections of even unimodular lattices of rank 24. Our starting point is their list of sections, including the local bounds in the accompanying supplement~\cite{S}.

There are two quite different sources of examples. Lin, Munemasa, Taniguchi and Yoshino~\cite{LMTY} used a lattice containing $A_9^2\oplus A_1$ to construct at least $246\,896$ isometry classes. The construction combines the 45 edges of $K_{10}$ with twelve balanced partitions of its set of colors. They proved that every maximum system in this construction is strongly maximal, meaning that it has no proper equiangular extension even in a larger space. Munemasa, Sz\"oll\H{o}si and Yoshino~\cite{MSY} used a lattice containing $A_5^3\oplus A_1^4$. Here the 36 entries of a Latin square of order six are supplemented by three sets of seven lines. Every such system admits a proper extension. Both papers determine the maximum sets inside their respective lattices. The second paper also reports a search that found no examples outside the two constructions.

\begin{theorem}\label{th:families}
Every system of 57 equiangular lines in $\RR^{18}$ is isometric to a member of exactly one of the following two families.
\begin{enumerate}
\item[\rm (E)] The edge construction of Lin, Munemasa, Taniguchi and Yoshino.
\item[\rm (L)] The Latin square construction of Munemasa, Sz\"oll\H{o}si and Yoshino.
\end{enumerate}
\end{theorem}

Theorem~\ref{th:families} leaves a counting problem. A change of labels in a coloring or a Latin square leaves the geometry unchanged. There is a further identification in the Latin square family. Some systems admit a description on the affine plane of order three, and the geometry need not distinguish the parallel class used to present the Latin square. Accounting for this ambiguity gives the following enumeration.

\begin{theorem}\label{th:count}
There are exactly $5\,417\,780\,033\,592$ isometry classes of sets of 57 equiangular lines in $\RR^{18}$. Of these, $5\,417\,739\,876\,568$ belong to {\rm (E)} and $40\,157\,024$ to {\rm (L)}.
\end{theorem}

The large first count has a combinatorial explanation. A proper edge coloring of $K_{10}$ with ten available colors determines a symmetric Latin square by putting the missing color at each vertex on the diagonal. McKay and Wanless~\cite{MW} counted these squares. The twelve additional lines restrict the group acting on the symbols to a copy of $S_4$. To count systems up to isometry we compute the corresponding fixed-point counts. In the second family the exceptional identification above reduces 48 orbits of presentations to just 16 isometry classes. All sixteen have the same Seidel spectrum. Corollary~\ref{cor:spectra} counts the classes with each of the two spectra found in~\cite[Corollary 6.3]{MSY}.

The same geometry resolves a question about lattice minima. For a system $X$ as in Theorem~\ref{th:families}, take representatives $v_i$ of squared norm five and set
\[
       \MX=\sum_{i=1}^{57}\ZZ v_i,\qquad
       \min\MX=\min_{0\ne v\in\MX}\ip vv .
\]
The Gram matrix is integral, so $\MX$ is a lattice. It is independent of the choices of signs. Write $\Nm(d)$ for the largest number of equiangular lines supported by shortest vectors of a common rank-$d$ lattice. Martinet~\cite[Conjecture 3.1]{M} predicted values for $d=16,18,19,20$. Djaljapayan, Liao and Yu~\cite[Theorem 6.12]{DLY} determined the values for $16,19,20$ and left $56\le\Nm(18)\le57$. Martinet had checked that the four systems of~\cite{GSY} generate lattices with a shorter vector. The supplement~\cite[Sections 7.3 and 9.1]{S} proves the existence of a shorter vector for all maximum systems in three models. Its remaining cases have a bound of 57 that does not decide whether equality is possible.

\begin{theorem}\label{th:shell}
For every $X$ in Theorem~\ref{th:families}, $\min\MX=4$. Dividing its shortest vectors by $\sqrt2$ gives one of the three root systems in Table~\ref{tab:main}. Each row occurs. In particular,
\[
                            \Nm(18)=56 .
\]
\end{theorem}
\begin{table}[ht]
\centering\small
\caption{Intrinsic invariants of the maximum systems. The discriminant is that of the rank-19 switching lattice $\WX$ defined in \eqref{eq:W}. Both signs of a shortest vector are counted. The last column is the maximum total number of lines in an extension to $\RR^{19}$.}\label{tab:main}
\begin{tabular}{@{}ccccc@{}}
\toprule
Family&$\disc\WX$&Scaled shortest vectors&Number&Extension\\
\midrule
(E)&2&$A_9^2$&180&57\\
(L)&6&$A_5^3\oplus A_1^3$&96&69\\
(L)&54&$A_1^9$&18&69\\
\bottomrule
\end{tabular}
\end{table}

To state the extension problem, fix $X$ in an $18$-dimensional subspace of $\RR^{18+k}$. Write $m_X(k)$ for the largest number of lines in an equiangular set containing $X$ in this space. The distinction between $m_X(k)$ and $N(18+k)$ already matters for $k=1$. The maximum of 72 in dimension 19, proved in~\cite{DLY} and independently in~\cite{GPZ}, cannot be attained by extending any maximum system from dimension 18.

\begin{theorem}\label{th:ext}
For every maximum system $X$ in dimension 18, $m_X(0)=57$. For $k\ge1$ the answer depends only on the discriminant of its switching lattice, as follows.
\[
\begin{array}{c|rrrrrrr}
 &\multicolumn{7}{c}{k}\\
 \disc\WX &1&2&3&4&5&6&\ge7\\\hline
 2&57&57&57&57&57&57&57\\
 6&69&69&69&69&69&69&69\\
 54&69&84&93&93&102&111&120
\end{array}
\]
For each Latin square system the inclusion-maximal extensions in dimension 19 have exactly the four possible sizes $66,67,68,69$.
\end{theorem}

The first row is the strong maximality theorem of Lin et al.~\cite[Theorem 8.4]{LMTY}. The other two rows agree in dimension 19, where we prove the sharp extension bound suggested by the experiments of Munemasa et al.~\cite[Remark 8.2]{MSY}. We also establish their feasible projection counts. In dimension 20 the two rows separate. At discriminant 6 every extension stays in at most one extra dimension. At discriminant 54 the orthogonal components admit two competing arrangements. A regular tetrahedron gives 36 new lines in three extra dimensions. A different arrangement in mutually orthogonal subspaces gives 63 new lines in seven. The change between these arrangements explains why the maximum stays at 93 when the ambient dimension increases from 21 to 22.

We count maximal extensions as well. Proposition~\ref{prop:maximal} counts actual sets in a fixed $19$-space. In higher dimensions there are continuous choices of the orthogonal complement coordinates. Theorem~\ref{th:polynomials} counts extensions up to orthogonal maps fixing the original space pointwise and determines the possible sizes of extensions admitting no further line in any dimension. Finally, Theorem~\ref{th:flags} allows isometries to permute the original lines. In dimension 20, for instance, there are exactly 64 isometry classes of pairs consisting of a maximum $18$-dimensional system and an $84$-line extension.

\paragraph{Proof strategy.}
The main obstacle to Theorem~\ref{th:families} is that a section of capacity 57 need not contain a compatible set of 57 vectors in dimension 18. We combine the support of low-rank projections with simultaneous restrictions of two linear functionals. This leaves three presentations. In one of them, 48 vectors are indexed by the lines of the affine plane of order three, four per line. Choosing a parallel class separates these 48 vectors into 36 and 12. The first 36 become the Latin square, and the other 12 join the nine remaining vectors to form the three seven-element sets. A relation on four signs identifies an admissible parallel class. More than one choice may work, and this ambiguity matters in the enumeration.

We then use the switching lattice to count the shortest vectors. A quotient of the Latin square relations has order one or three. It gives a direct proof of the two possible switching lattices in~\cite[Theorem 7.4]{MSY} and leads to a uniform calculation of extensions. The family classification, the minimum and the extension bound require no new computer enumeration. Section~\ref{sec:count} gives the finite calculations for Theorem~\ref{th:count}. The crucial point there is to recover the group acting on each presentation from the geometry of the lines. Section~\ref{sec:higher} returns to the extension problem. Its proof uses only the Latin projection data of Section~\ref{sec:ext}, so it also applies within that construction independently of the exhaustion argument.

\section{The two constructions and the switching lattice}\label{sec:models}

Put $p_i^{(m)}=e_i-\one/m$ in the zero-sum subspace of $\RR^m$. These are the vertices of a centered regular simplex with squared distance two. For $I\subseteq[m]$ put $p_I^{(m)}=\sum_{i\in I}p_i^{(m)}$, so that
\begin{equation}\label{eq:subset}
 \ip{p_I^{(m)}}{p_J^{(m)}}=|I\cap J|-|I||J|/m .
\end{equation}
We suppress the superscript when the size is clear. We write $A_{m-1}$ for the lattice of integral vectors in this zero-sum subspace. The class of $p_I$ modulo $A_{m-1}$ depends only on $|I|$ and has label $|I|\bmod m$ in its discriminant group. We use the standard conventions of~\cite{CS}.

Following the switching-root construction of~\cite{CKMY,LMTY}, take a vector $\rho$ of square two perpendicular to the representatives. Set $f_0=\rho/2$ and
\begin{equation}\label{eq:W}
         x_i=f_0+v_i/\sqrt2,\qquad
         \WX=\ZZ\rho+\sum_i\ZZ x_i .
\end{equation}
Then $x_i^2=3$, $\ip{x_i}\rho=1$ and $\ip{x_i}{x_j}\in\{0,1\}$ for distinct indices. We call these the affine representatives. Reversing $v_i$ replaces $x_i$ by $\rho-x_i$, preserving $\WX$. We describe families (E) and (L) by giving $u_i=x_i-f_0=v_i/\sqrt2$, which have square $5/2$ and absolute mutual inner product $1/2$.

\subsection{The edge family}
Use two orthogonal ten-vertex simplices $p_i,q_i$. Properly color the edges of $K_{10}$ from a palette of ten colors. A color may be unused. Take the 45 vectors
\begin{equation}\label{eq:edge}
                    p_{c(ij)}+q_i+q_j\qquad (i<j)
\end{equation}
and twelve vectors $p_B$ for five-subsets $B$ of the palette, with any two meeting in two or three elements. Complementation reverses a vector $p_B$. Formula~\eqref{eq:subset} gives the required inner products. These are the data of~\cite[Sections 4--6]{LMTY}, up to reversing the simplex coordinates. For example, a one-factorization supplies the edge coloring. Label the palette by the four vertices and the six directed Hamilton cycles of $K_4$. For each arc $i\to j$ use the three vertices other than $i$ and the two cycles through the arc, as in~\cite[Proposition 3.2]{DLY}.

\subsection{The Latin square family}
Use three orthogonal simplices $p_{r,i}$, $1\le r\le3$, $i\in\ZZ/6\ZZ$, and three further orthogonal vectors $f_1,f_2,f_3$ of square $1/2$, perpendicular to all simplices and $f_0$. Take
\begin{equation}\label{eq:latin}
             p_{1,i}+p_{2,j}+p_{3,k},\qquad k=S(i,j),
\end{equation}
for a Latin square $S$. Add seven vectors for each $r$ of the form
\begin{equation}\label{eq:HC}
             p_{r,I}+f_s+\epsilon f_t,\qquad
       |I|=3,\quad \epsilon=\pm1,\quad (r,s,t)\text{ cyclic}.
\end{equation}
For a fixed $r$, triples at the same sign meet in zero or one point and triples at different signs meet in one or two points. These conditions are necessary and sufficient by~\eqref{eq:subset}. They describe the construction of~\cite[Theorem 6.1]{MSY}.

\begin{lemma}\label{lem:stars}
For each $r$, one sign occurs four times and the other three times. The four triples are the four stars of a $K_4$ on its six edge labels. The other triples are paths of length three. All seven triples represent distinct complementary pairs.
\end{lemma}
\begin{proof}
A complementary pair at one sign prevents any third triple at that sign. In a family of $b$ triples meeting pairwise in one point, the six degrees satisfy $\sum d_i=3b$ and $\sum d_i^2=b^2+2b$. Cauchy's inequality gives $b\le4$, with all degrees two at equality. Thus four triples label the vertices of $K_4$, and each symbol labels the edge joining its two triples. A triple meeting every star in one or two points has degree sequence $(2,2,1,1)$, so is a path. Neither sign admits a complementary pair at these sizes, and opposite signs cannot use the same or complementary triples.
\end{proof}

\section{Reduction to three marked sections}\label{sec:cut}
We use the following result of the section analysis in~\cite{DLY,S}. Throughout, $\supp$ denotes the consolidated supplement of 8 December 2026~\cite{S}. References such as B.41 and (139) retain the appendix numbering of $\supp$. A \emph{mark} is a perpendicular root subsystem of type $A_2$.

\paragraph{The input.}
By~\cite[Theorem 3.1 and Lemma 2.7]{DLY}, the system spans dimension 18 and has cosine $1/5$. There is a rank-24 even unimodular lattice with a mark and vectors $w,a_i$ perpendicular to the mark satisfying
\[
          w^2=6,\qquad a_i^2=4,\qquad \ip{a_i}w=3,\qquad
          v_i=\sqrt2(a_i-w/2).
\]
Here $a_i$ and $w-a_i$ give the two choices on one axis. We use $a_i$ to distinguish these points from the norm-three affine representatives in~\eqref{eq:W}. Two axes are compatible if the absolute inner product of their $v_i$ is one. The ambient lattices are those in Niemeier's classification~\cite{Nie}. We use the section inventories of $\supp$, Appendices C--L, the two strengthened bounds in Sections 5.1 and 5.2, and the equality reductions in Section 7.3.

\begin{proposition}\label{prop:three}
Every compatible selection of 57 axes of rank at most 18 in these marked sections admits one of the following presentations from $\supp$:
\begin{enumerate}
\item the $(0,0,d_{111})$ section of $A_9^2D_6$ in C.10,
\item the nonad section $N$ of $A_2^{12}$ in D.4,
\item the three-triality section $R_b$ of $A_5^4D_4$ in G.3.
\end{enumerate}
\end{proposition}

We prove Proposition~\ref{prop:three} in Sections~\ref{sec:cut}--\ref{sec:large}. We give the strict cuts separately so that one can check each of them against the corresponding inventory. Unless specified otherwise, the vectors in these sections are the $v_i$ of square five.

A cell is one family in the indicated inventory. Its capacity is an upper bound on the size of a compatible selection in the cell. The loss is the capacity minus the selected size. A cell is full when the loss is zero. We work throughout with a selection of size 57.

\begin{lemma}\label{lem:support}
If a linear map on the span has rank one then at least nine selected vectors have nonzero image. For rank at least two, at least seventeen do. In particular, if all candidate nonzero images have total capacity at most sixteen and capacity at most eight on each line, all selected images vanish.
\end{lemma}
\begin{proof}
As in \cite[Lemma 2.8]{DLY}, the kernel has dimension at most 17 or 16. The bounds $N(17)=48$ and $N(16)=40$ from~\cite{GSY,Low} give the two assertions on subtracting from 57. For the last assertion both positive ranks are impossible. In applications, deleting a cell by this argument means that no vector in the selected set can lie in that cell.
\end{proof}

We use this observation also on the difference space of an equal-coordinate block. In such a block the fixed parts are constant on the coordinates and hence project to zero. Write
\[
 H(m,k)=\{\sqrt2(\mathbf1_I-\tfrac{k}{m}\mathbf1): |I|=k\},\quad
 S_m=H(m,1),\quad E_m=H(m,2).
\]
Thus $S_m$ is a centered simplex with squared distance four. A cross-polytope $X_t$ consists of the $2t$ signed coordinate vectors of length $\sqrt2$ in a $t$-space. A product of symbols denotes sums of vectors from mutually orthogonal factors and a fixed orthogonal mean. Signs of entire factors may change as in the inventories. A selection in a product of two simplices is a matching. With three simplex factors it is a partial Latin array, meaning that no two entries agree in two positions. In $S_m E_l$ the edges on $l$ points are distinct and edges of any one color form a matching. These facts follow by taking inner products, as in Appendix A. In $X_t S_t$ each signed cross vertex occurs at most once, and each simplex symbol at most twice, with opposite cross vertices if used twice.

\subsection*{Coverage of the equality argument}

The $A_2$ mark rules out the Leech lattice and $A_1^{24}$. Among the thirteen hosts of Theorem C.1 only $A_9^2D_6$ reaches 57. Theorem J.1 and Appendix J.2 remove $A_8^3$. Table~\ref{tab:cases} records the cases needing attention, retaining the names in $\supp$. The remaining rows have bounds at most 56. In detail, for $A_2^{12}$ use Lemma D.3 and Theorem D.1. For $A_3^8$ use Proposition E.11 for eleven types, the two strengthened cuts for types 8 and 10, and E.12--E.18 for the remaining identifications. For $A_4^6$ use (86), (89), (90) and F.3--F.4. For $A_5^4D_4$ the scalar and projection bounds in G.2--G.4 leave two unmarked cases and the two entries equal to 57 in (100). For $A_6^4$, $A_7^2D_5^2$, $D_4^6$ and $D_6^4$ the corresponding starting tables are (110), the table in I.3, (134) with K.3, and (139) with L.2. The table lists possible presentations, without asserting that the resulting isometry classes are disjoint.
\begin{table}[ht]
\centering\small\renewcommand{\arraystretch}{1.05}
\caption{Cases after the cited strict bounds. The last column lists the models retained here.}\label{tab:cases}
\begin{tabular}{@{}lll@{}}
\toprule
Root system & Cases to examine and source in $\supp$ & Retained\\
\midrule
$A_9^2D_6$ & $(0,0,d_{111})$ in C.10 & edge model\\
$A_2^{12}$ & $H_r,H_u,N$ in D.2--D.4 & $N$\\
$A_3^8$ & $4,5,11,13,14,16$ in E.5--E.8 & none\\
$A_4^6$ & $D,L_2^+,S_0,L_1,L_2^-,I$ in F.3--F.5 & none\\
$A_5^4D_4$ & $R_b,R_{DA},M_6,F_3$ in G.3--G.5 & $R_b$\\
$A_6^4$ & $R_{111},F_2^-$ in H.2--H.3 & none\\
$A_7^2D_5^2$ & $R_8$ in I.3 & none\\
$D_4^6$ & $R_{42},L_1$ in K.3 & none\\
$D_6^4$ & rows 4 and 9 of (139) in L.1 & none\\
\bottomrule
\end{tabular}
\end{table}

\section{Two sections that occur in more than one host}

\subsection{Five vertices with triangle factors}
\begin{lemma}\label{lem:k5}
The five-vertex model of Theorem B.15 has capacity at most 56 in rank at most eighteen.
\end{lemma}
\begin{proof}
The ten edges $ij$ of $K_5$ have cells $z_{ij}+p_i+p_j\pm g_{c(ij)}$ of capacity six. Here $p_i$ ranges over a centered triangle in a plane $E_i$, and the five sign directions are orthonormal. Each color occurs twice. The additional five-sign cell has capacity five. Thus there are at most eight losses. Choose a nonzero normal in the ambient 19-space and let $s$ count its nonzero triangle restrictions.

For $s\ge2$ Lemma B.14 gives at least $2s(5-s)+\binom{s}{2}\ge10$ losses. For $s=0$ a nonzero mean restriction is nonzero on at least three edges by the frame identity in B.15, as its total squared evaluation is $10/3$ times its squared norm and each term is at most $4/3$ times that norm. Each such edge loses at least three, since it permits at most one sign and the surviving pairs form a matching. With zero mean restriction an active sign empties two edges.

For $s=1$ each of the four incident edges at the active vertex loses at least two, so each must have size four. Projection to the active plane has support sixteen. On any one line there are at most eight images, since a fixed triangle symbol permits at most one entry per sign on each of four edges. Lemma~\ref{lem:support} gives a contradiction.
\end{proof}

In $H_u$ the five two-root partner cells project to the upgraded factor with total capacity ten and at most five on a line, by D.3. In $D$ of F.3 the five quadratic cells have the same bounds at infinity. In both cases all other projections there are zero. Lemma~\ref{lem:support} deletes those cells, and Lemma~\ref{lem:k5} applies to the remainder.

\subsection{Four triangles and six signs}
The model in Appendix B, Section B.14 (Theorem B.41), occurs in both $H_r$ and type 14 of $A_3^8$. We include the details of the one-unit improvement since the equality budget changes several steps of the proof.

\begin{lemma}\label{lem:b41}
The eighteen-cell model in Theorem B.41 has capacity at most 56 in rank at most eighteen.
\end{lemma}
\begin{proof}
Four triangle planes $E_i$, six orthogonal unit sign directions $f_s$ and a six-dimensional mean space with basis $z_{ij}=z_{ji}$ form an orthogonal decomposition of a 20-space. The cells and their capacities are
\[
 P_{ij}=z_{ij}+\{p_i+p_j\}\ (3),\qquad
 B_{ij}=y_{ij}+\{p_i\pm f_s\pm f_t\}\ (4),
\]
\[
 2y_{ij}=z_{ij}+z_{jk}+z_{jl}-z_{kl},
\]
where $\{i,j,k,l\}=\{1,2,3,4\}$. The pair triangles may be independently reversed. There are six unordered $P$ and twelve ordered $B$ cells. For each $i$ its three $B$ cells use a common triangle and a perfect matching of the six signs. The four matchings are edge-disjoint. The total loss is nine. With a fixed triangle symbol in a binary cell, two words must differ at both signs, so its multiplicity is at most two.

\smallskip\noindent\textit{Scalar restrictions.}
For a nonzero normal let $q$ count active triangles and $U$ the active signs. Write $x_{ij},b_{ij}$ for the mean evaluations, $s_j=\sum_{i\ne j}x_{ij}$ and $X=\sum_{i<j}x_{ij}$. Then
\[
 2b_{ij}=s_j-x_{kl},\qquad \sum_{j\ne i}b_{ij}=X/2.
\]
If two colors $c,d$ have zero binary means, direct substitution gives
\begin{equation}\label{eq:means}
 x_{cd}=t,\qquad x_{ab}=t/3,\qquad
 x_{ac}=x_{ad}=x_{bc}=x_{bd}=-t/3
\end{equation}
for the remaining colors $a,b$. A third zero color forces $t=0$.

Suppose $q\le2$. A pair with one active endpoint loses at least one, since a nonconstant three-list has multiplicity at most two. In an inactive color a binary cell meeting $U$ loses at least two. In an active color a cell with exactly one active sign loses at least one, since each triangle symbol determines that sign and cannot occur twice with the same sign there. For $|U|=1$ this costs at least $q(4-q)+2(4-q)+q$, and for $|U|\ge2$ at least $q(4-q)+2(2(4-q)-1)$, by counting the matching edges at two active signs. Among cases with $U\ne\varnothing$, the only possibility within nine is $q=0$, $|U|=1$. A nonzero pair mean would cost three further losses, so all means vanish. Then four binary cells are empty. Hence $U$ is empty in all cases under consideration.

For $q=0$ two nonzero pair means and at least one nonzero binary mean cost ten. A single nonzero pair mean forces a nonzero binary mean in every color. For $q=1$ a nonzero pair mean off the active vertex costs three, plus four for some inactive binary cell by \eqref{eq:means}, plus three crossing losses. Otherwise the three incident evaluations $a,b,c$ give three copies of $(a+b+c)/2$ and the six signed half-differences in the inactive binary cells. A nonzero sum gives at least three nonzero values, and with sum zero a nonconstant triple gives at least four nonzero differences. If all vanish, the three active pairs and three active binary cells each lose at least two.

For $q=2$ the four crossing losses allow at most one nonzero inactive binary mean. Equal color sums rule out exactly one. Apply \eqref{eq:means}. If $t=0$, all six active binary cells lose at least two. Otherwise $P_{cd}$ loses three and $P_{ab}$ loses at least one, as a full matching has zero mean evaluation. This already costs eight. In \emph{each} active color the three binary means are $-2t/3,t/3,t/3$. Full cells would require two distinct repeated levels in the same nonconstant three-list. Both colors therefore lose at least one more. We have proved $q\ge3$ for every nonzero normal.

\smallskip\noindent\textit{Two simultaneous normals.}
The previous argument is the nine-loss version of the scalar step in B.41. The extra loss is decisive for the next step. A selection of rank at most 18 in a 20-space has at least two independent normals. Take a plane $N$ of normals and evaluate vectors in $N^*$. Put $r_i=\rk(E_i\to N^*)$. Four compatible vectors are independent by diagonal dominance, so a full binary cell in its local five-space has image rank at most one. A full pair identifies the images of its triangle planes by summing the three equations and then subtracting the means. If $m$ of the $r_i$ are two, losses are at least $3m+m(4-m)$, exceeding nine for $m\ge2$. A full pair would now have both images on a common line or zero. A nonzero normal annihilating both contradicts $q\ge3$. Here and below we use the consequence of $q\ge3$ that no two triangle images can be contained in a single line in $N^*$. Thus every pair loses at least one and only three losses remain for all binary cells.

If $m=1$ the rank-two color accounts for all three remaining losses, one at each binary cell. Thus the other three colors are full. Their images are nonzero distinct lines by the scalar restriction, and the full matchings force all sign images to vanish. Each full color then has three identical nonzero mean images, the negatives of the unique repeated triangle level. Their sums cannot be the same in different lines. If $m=0$, the four images must again be distinct nonzero lines $L_i$. At least one color $i$ is full, putting every sign image in $L_i$. A nonzero sign image would occur in a deficient cell in each other color, accounting for all three losses. Two nonzero signs cannot share a cell in all three other matchings, so there is just one. In each of those three cells the sign and triangle images are independent. The sign is fixed and at most two triangle symbols are possible, each used at most once. This costs at least six losses. Thus all sign images vanish. Every binary cell is nonempty, so the common color sum belongs to all $L_i$ and is zero. A full color has nonzero sum, the last contradiction.
\end{proof}

For $H_r$ remove the root support of size at most six (D.2). For type 14 remove the marked-line support of size at most six (E.15). Both deletions follow from Lemma~\ref{lem:support}. The identifications in D.2 and E.15 now apply.

\section{The remaining octacode and five-coordinate cases}
\subsection{The host \texorpdfstring{$A_3^8$}{A3(8)}}
The cases of types 8 and 10 are excluded by the strict bounds in $\supp$, Sections 5.1 and 5.2, using E.14 and E.12. Type 14 was handled above. By E.11 and E.16 it remains to discuss types 4, 5, 11, 13 and 16.

\paragraph{Types 4 and 5.}
Use E.6 and the upgraded odd inventory in E.4. Let $p_i=e_i-\mathbf1/4$ and $v=p_0+p_1-p_3$ in the upgraded factor. The nonroot pairs project to the line of $p_2$. Apply the quotient map
\[
                     x\longmapsto(x_0-x_3,x_1-x_3)
\]
in that factor. The root endpoints $e_0-e_3$, $e_1-e_3$, $(1,1,-1,-1)$ give directions $(1,0),(0,1),(1,1)$ after centering by $v/2$. Each of the first two has capacity at most five. Indeed the two choices split the binary cube into two fixed-sign slices, each with at most two words, and each of the three triangle--sign cells permits one word per fixed sign. The last direction has one axis. The total is at most eleven, so the entire root contribution vanishes by Lemma~\ref{lem:support}. Type 5 has at most $57-9=48$ left. In type 4 the uncut total after marking is 66, with root capacity eleven, leaving at most 55.

\paragraph{Types 11 and 13.}
The two separating functionals in E.7 for type 11 each see only one four-cell matching of capacity eight. Both matchings disappear, leaving $66-16=50$. In type 13 the functional of the added root sees only the root cells, of capacity five after marking, by E.4--E.5. This leaves 52.

\paragraph{Type 16.}
The 21 edges of $K_7$ have capacity three each. In the notation of E.17 the means span a seven-space even after deleting two, since $20/3-2(7/3)>0$ in (76). At least 19 cells are occupied and at least 15 are full. If the full-edge graph is disconnected, it must be $K_6$ and an isolated vertex. The remaining six edges have size two each. Projection to the isolated triangle plane then has rank two, since symbols in each edge are distinct, but support only twelve. Otherwise full-edge bijections propagate triangle evaluations throughout the connected graph. Any normal zero on one triangle vanishes on all of them and then on the occupied means. The space of normals in dimension 21 thus injects into a plane, whereas its dimension is at least three.

\subsection{The host \texorpdfstring{$A_4^6$}{A4(6)}}
Use F.2--F.5, with $P=S_5$, $E=E_5$, $Q=S_4$, $X=E_4$, $T=S_3$ and $B=S_2$. Here $X$ is a three-axis cross-polytope. The subscripts below refer to the coordinates $0,1,2,3,4,\infty$ of F.2. Case $D$ is covered by Lemma~\ref{lem:k5}.

\paragraph{The marked rows in (89)--(90).}
In $S_0$ the marked four-coordinate difference space retains just one $Q$ vertex. Its support is at most five from the root cell and four incident $QQ$ cells. In $I$ the marked unit block similarly supports at most $3\cdot1+2=5$ from three $QT$ cells and a $B^2Q$ cell. In either case these terms vanish and the displayed total 57 drops.

In $L_1$ the marked zero factor retains two simplex vertices $p,q$ and their sum from the subset factor. The projecting cells are two $BPT$ cells of capacity four each, one $BE$ of capacity one and one $PQ$ of capacity two. At each of the first two lines there are at most $2+2+1=5$ entries and on the sum line at most one. Their support vanishes as well.

\paragraph{The six cells of $L_2^+$.}
The projection of the roots in F.4 has support at most fourteen, at most four per line. After its deletion the cells of (87) are
\[
\begin{array}{c|cccccc}
 &P_0T_3Q_4&E_0Q_1&X_1B_3X_4&Q_1T_3P_\infty&P_0B_3P_\infty&Q_4E_\infty\\
\text{capacity}&12&8&8&12&10&8 .
\end{array}
\]
There is only one loss. Take a normal in the 19-space of F.4. If both eight-point simplex--edge cells are full, Lemma A.19 annihilates their two pairs of factor spaces and their independent means. Every mean is then annihilated. The third cell annihilates $B_3$ and a full twelve-point cell uses all triangle symbols, annihilating $T_3$.

If either simplex--edge cell is deficient, the other is full. The full third cell spans its seven-space by Theorem A.25, annihilating $Q_1,Q_4,B_3$ on their underlying spaces. The full fifth cell contains a perfect matching at each sign. Since one five-vertex simplex is already annihilated, the other has a constant evaluation, hence zero. This also annihilates the fifth mean. That mean is $2(z_E-z_B)$ by (88), independent of the surviving full simplex--edge mean $z_B$ or $z_E$. The full twelve-point cells now kill the triangle as before.

\paragraph{The eight cells of $L_2^-$.}
The increased mark removes the roots. We spell out the rank calculation for the remaining 57 places. From (80)--(83) the nonempty pairs have the following varying parts. A simplex or subset may carry an overall minus sign.
\[
\setlength{\arraycolsep}{3.5pt}
\begin{array}{c|cccccccc}
g\text{ index}&2&3&8&9&12&15&20&21\\
\text{factors}&P_0Q_1B_3&Q_1T_3Q_4&E_0T_3&P_0X_4&X_1P_\infty&T_3E_\infty&B_3Q_4P_\infty&P_0P_\infty\\
\text{capacity}&8&12&6&6&6&6&8&5
\end{array}
\]
All must be full. The variable spaces have dimensions $4,3,2,1,3,4$, totaling 17. The fixed means span a further three-space $Z$. Here is a direct way to verify the dimension and the independence used below. Write the target as $(0,m_1,M_2,m_3,m_4,0)$ where $m_j$ is the centered indicator of the first $j$ positions and $M_2$ is the centered list $(1,1,1,0,-1)$. At factor 2 the two minimum endpoints agree on the first three and the last coordinates of their indicator lists and differ at the fourth. The mean directions in the four nonzero factors are thus $m_1$, the centered fourth unit vector, $m_3,m_4$. Orthogonality to $w$ gives dimension at most three. Recording the first coordinate in each of these four factors, multiplying the centered representatives by $60\sqrt2$, and averaging over each entire candidate cell gives
\[
 \begin{array}{c|rrrr}
 2&24&12&0&-12\\
 3&24&-12&-8&6\\
 21&48&-12&-24&12
 \end{array}
\]
of rank three. These rows can also be obtained by subtracting the partner's mean indicator from the first endpoint's mean indicator and centering each block.

A normal annihilates the variable spaces in cell 3 and its mean. Indeed, at each triangle symbol there is a perfect matching of the two four-symbol sets. Summing over a matching makes all triangle evaluations equal, hence zero, and annihilates the mean. Each symbol on one side meets three distinct symbols on the other with equal evaluation. The three-subsets intersect, forcing constant evaluations on both sides. Similarly the perfect matching of cell 21 annihilates its mean. Consequently the restriction of the normal to $Z$ has at most one degree of freedom. This restriction is injective on the normal space. If all means vanish, cell 2 uses four distinct $P_0$ symbols at each sign, and the two sets overlap. Subtracting the equations at a common symbol annihilates $B_3$. Four simplex evaluations vanish and centering annihilates the fifth. Cell 21 annihilates $P_\infty$. All variable spaces now have zero evaluation. This bounds the normal dimension by one in a 20-space, a contradiction.

\section{The mixed \texorpdfstring{$A_5^4D_4$}{A5(4) D4} sections}
We retain $R_b$ for Section~\ref{sec:recognition}. Here $J$ and $K$ of G.2 denote the simplex and the two-subset family on a block of size five. By G.3--G.5 only $R_{DA},M_6,F_3$ require further analysis.

\paragraph{Two marked rows.}
In $M_6$ consider the difference space of the five equal coordinates at the unit factor. After marking, its two surviving simplex vertices $p,q$ and their sum give the same three-line test as before. In (100) the supports have capacities $1,2,2,4$ from $K$, the two $TJ$ and $JB^2$, respectively. The first contributes only on the sum line. Thus no line has more than eight and the total is nine. These cells vanish.

For $F_3$ the increased component is the centered $(2,1,0,0,0,0)$. A minimum pair has both indicators at the doubled coordinate and splits the single coordinate, hence its centered difference is on the line of the centered second unit vector. Of the roots, (100) leaves just three places from $QJ$, with the $X$ cell absent. The root endpoint there is $e_1-e_j$ for the sole unmarked zero position $j$ in the four-block. Its centered difference has unequal entries within that block. Projection to its difference space therefore deletes all three places.

\paragraph{The four cells of $R_{DA}$.}
The root support is at most six and vanishes by G.4. Use the notation of Proposition B.28, with centered evaluation lists $A,B,C$ of length six, $D$ of length four and $t$ the evaluation at the fixed vector $z$. The two edge equations and the rectangular equation are
\[
 B_i-C_j-C_l+2t=0,\qquad B_i+A_j+A_l-2t=0,\qquad A_i+C_j+D_k+t=0.
\]
The remaining cell $H$ uses a three-subset of the $B$ simplex and a two-subset of the $D$ tetrahedron modulo simultaneous complementation. Only three lines of the capacity table of B.28 reach 57.

\begin{enumerate}
\item Suppose $A$ is active, $C=D=0$ and $B$ is active. Equality requires 20 rectangular entries. At least five $A$ symbols have value $-t$, hence the list is $(-t,-t,-t,-t,-t,5t)$ with $t\ne0$. The full first edge family needs five colors of value $-2t$ and the sixth value is $10t$. In the second edge family a pair among the five ordinary symbols would require $B_i=4t$. This leaves at most five edges, below thirteen. Exchanging $A,C$ with the corresponding signs gives the same conclusion.
\item If $A=C=0$ and $D$ is active, both full edge families require at least five colors at each of $2t,-2t$. Thus $t=0$. The nonzero centered four-list has at most two zeros, allowing at most twelve rectangular entries instead of eighteen.
\item If $A=C=D=0$ and $t=0$, the nonzero $B$ list has four zeros to support twelve edges. Its two remaining values are opposite. Orient each $H$ vector so its triple contains both exceptional positions, which is possible since the triple has zero evaluation. Two different such triples have pairing one. A repeated signed tetrahedron pair-sum would then give total pairing three, and the same triple cannot repeat with the same signed sum either. There are just six signed sums, below the required nine.
\end{enumerate}

\section{The remaining large root components}\label{sec:large}

\subsection{The host \texorpdfstring{$A_6^4$}{A6(4)}}
In $R_{111}$ the only remaining mark is the active triple of H.3. The three cyclic seven-symbol edge cells of Corollary A.20 have a common mean and three six-dimensional variable spaces, each appearing once as the vertex space and once as the color space. A normal nonzero on the mean or on two variable spaces cuts all three cells to at most eighteen each. If only one variable space is active, the cell in which it gives vertex weights requires endpoint sums zero. For a nonzero centered seven-list with $z$ zeros there are at most
\[
                   \binom z2+\left\lfloor(7-z)^2/4\right\rfloor
\]
such edges, by separating positive and negative entries. Here $0\le z\le5$, and this bound is at most twelve. Even two full other cells cannot give 57.

For $F_2^-$, (104), (107) and (110) give twelve root places and $3S_3E_6[9]+3S_6^2[6]$, where brackets denote capacities. The three unit factors are cycled by the symmetry in H.1 (conjugate the order-three action to fix the exceptional position). Each occurs in the six-symbol matchings, since there are three such cells and each has two unit factors. A mark at any of them reduces a six-symbol matching to at most three. Up to sign the exceptional factor is the centered $(1,1,1,0,0,0,-1)$. A mark on the ones removes the mixed root choices $e_j-e_7$ with $j$ among the ones. A mark on the zeros removes the three-symbol variation in $S_3 E_6$. Indeed the endpoint indicator sums in this block are $(2,2,2,1,1,1,0)$, so the varying three-symbol subset has size one or two on the zeros. Every mark lowers the total below 57.

\subsection{The host \texorpdfstring{$A_7^2D_5^2$}{A7(2)D5(2)}}
By I.3 only $R_8=(0,0,2e_1,r_D)$ with a mark in the doubled unit factor remains. All minimum endpoint pairs have first $D$ components $e_1,e_1$, since every minimum has first coordinate at most one. The root cell has a nonzero cross vertex perpendicular to $e_1$, and the mark reduces its capacity to five. Projecting there deletes that cell. The remaining capacity is 52.

\subsection{The host \texorpdfstring{$D_4^6$}{D4(6)}}
By K.3 and Theorem B.20 the unresolved presentations are precisely the three models B.23--B.25. In the first model the cross frames incident at each vertex are the three distinct triality frames. To check this last detail, insert $b=1,\omega,\omega^2$ in $h(1,b,0)$ and $h(1,b,b^2)$ of (133). Each of the last four positions has one occurrence of each nonzero class. Vectors of distinct frames have nonzero pairings, directly from the vector and half-sign descriptions of $D_4$.

\paragraph{Six edges of $K_4$ (B.23).}
Each edge has capacity ten and proper-section capacity nine. A normal in the 19-space can be active on at most one vertex space, since two would cut five edges. With one active space all three other edges must be full. They use all three sign colors and kill the sign evaluations. With no active space a nonzero sign evaluation would empty two edges. Thus exactly one vertex space is active and each incident edge has nine entries. On its active side at least three cross directions must survive, since with at most two the cross bound of A.25 is $\lfloor4(2+4)/3\rfloor=8$. The normal would have to lie along the omitted fourth axis in each frame. Distinct triality frames share no axis.

\paragraph{One tetrahedral cell and six independent cells (B.24).}
Only three losses are allowed. A normal active on any of the three tetrahedral spaces $W_j$ costs four by B.8. With these spaces inactive, a nonzero restriction to $X$ permits at most six signed cross vertices in each incident $X_4S_4$ cell, since an affine hyperplane cuts the cross-polytope in at most six vertices. A nonzero restriction to the triangle plane $E$ permits at most two symbols in each $X_3S_3$ cell, hence at most four entries. Either loss is at least six in total. A pure mean normal empties an entire cell of size at least six by the spanning condition in K.3.

\paragraph{The $K_{2,3}$ model (B.25).}
Let $N$ be a normal plane. The proof of B.25 excludes restriction ranks zero and one on the span of the tetrahedral cell, with bounds 52 and 54. Its nonemptiness argument still applies at 57, since the six cells of capacity eight share at most seven losses. At rank two this cell has at most eleven entries, and the six independent cross--simplex cells lose at least the sum of the ranks of the restrictions to their spans. This sum is at least two since the spans generate the ambient space. Equality at 57 therefore requires exactly eleven tetrahedral entries and at most two lost entries elsewhere. Each active $W_j$ cuts two distinct cells, so only one $W_j$ can be active. At least three of its four symbols occur among the eleven entries, since each supports at most four. Subtracting their vanishing equations annihilates two independent differences in that three-space. Its image has dimension at most one and contains the mean image by any selected equation. This contradicts rank two.

\subsection{The host \texorpdfstring{$D_6^4$}{D6(4)}}
Row 3 of (139) has marked capacity at most 56 by L.2. In the two rows of total 57, it suffices to exhibit a single strict local loss for each possible location. We use the notation of L.1. In signed coordinates an $A_2$ mark imposes equality on a signed triple, deleting three cross directions whenever it lies in the corresponding free block.

\paragraph{Row 4, $(f,r,0,0)$.}
The first centralizer is $A_3\oplus D_2$ with $f=(1,1,1,1,0,0)$. Its $A_2$ mark fixes a triple among the four ones, removing the two-subset $X_3$ in the two-root cell. A mark in the second factor lies in the free $D_4$ of the root centralizer and cuts $T(3,4)=9$ to at most $T(3,1)=5$, where $T(a,b)=\lfloor4(a+b)/3\rfloor$. Either zero factor occurs as $X_6$ in a $BX_4X_6$ cell, cutting its bound from thirteen to nine. Indeed the two choices of the first spinor in the permutations of $0vsc$ interchange the final vector and zero positions when the second component is a spinor.

\paragraph{Row 9, $(0,e_1,q_s,p_c)$.}
A mark in the zero factor cuts the $X_6 S_6$ product $P_2$ of (142) from twelve to at most six. In the vector factor it cuts the root product $J(5,5)$ to $J(5,2)=4$, with $J(a,b)=2\min(a,b)$. In $q_s=(-3/2,1/2,\ldots,1/2)$ only the last five positions support the mark, and the five choices $-e_1+e_j$ in that same root product drop to two. In $p_c$ make its signs positive for the equality test. Root choices are now pairs of six coordinates. The marked triple must be avoided, leaving only three possible pairs in the colored-edge cell of original capacity fifteen. This completes the strict bounds.

\begin{proof}[Conclusion of the proof of Proposition~\ref{prop:three}]
The first row of Table~\ref{tab:cases} is the sole surviving row of C.1. The two common section arguments remove $H_r,H_u$ and the corresponding rows of E and F. The remaining cuts remove every entry in the second column except $N$ and $R_b$ in addition to the first row. This proves the proposition.
\end{proof}

\section{Recognition of the two families}\label{sec:recognition}
We return to $u=v/\sqrt2$. The input from $\supp$, Section 7.3, is the equality reduction within each of the three sections. We explain the resulting identifications. The one requiring a change of coordinates is the nonad.

\subsection{The edge and triality sections}
In C.10 equality requires all 45 edges and twelve balanced signs on the ten color coordinates. After rescaling these are precisely~\eqref{eq:edge} and the vectors $p_B$. Two edges meeting in one point cannot have the same color. The inner products of the balanced signs give $|B\cap B'|=2$ or $3$.

In $R_b$, the inventory of G.3 consists of a product of three six-vertex simplices, and three families of triples paired with the three triality frames of $D_4$. In the $u$ normalization a frame consists of four orthogonal unit directions. Directions from different frames have absolute inner product $1/2$. The ambient dimension is $3\cdot5+4=19$.

We recall the loss argument of G.5 and Section 7.3 to specify the equality information needed. Let $s$ count the simplex spaces on which a normal is nonzero. If $s=1$, the bounds are $24+10+11+11=56$. If $s=2$, equality needs 26 entries in the product and ten in both affected triple families. Lemma G.4 forces both evaluation lists to consist of two opposite nonzero values repeated three times each. At most eighteen pairs can then have sum zero. If $s=3$ and all three triple families reach ten, the three balanced lists allow at most two opposite sign patterns and hence at most eighteen product entries. Otherwise the bound 28 of Corollary B.5 forces 28 entries and two balanced lists. When their absolute levels differ, a fixed third symbol allows at most three entries. When they agree, $z$ zeros in the third list allow at most
\[
                         \min(6z,18)+3(6-z)\le27 .
\]
This leaves $s=0$. A hyperplane in the $D_4$ factor containing three directions of one frame contains none from the other frames. Otherwise at most two directions survive per frame, allowing at most seven entries in each by Lemma G.4. Equality therefore uses a full Latin square and exactly two directions and seven entries in each triple family.

Let $U_r$ be the plane of the two directions of frame $r$ in this three-dimensional hyperplane. For $r\ne s$ the sum of squared pairings between their two orthonormal bases is $4(1/2)^2=1$. For planes in three-space this sum equals one plus the square of the inner product of their unit normals, as is seen by taking the trace of the product of their projections. Thus their three normals $n_r$ are orthonormal. Each chosen direction in $U_r$ has squared projection $1/2$ onto each other plane. Its coordinates on $n_s,n_t$ have absolute value $1/\sqrt2$. Taking $f_j=n_j/\sqrt2$ and orienting the axes gives exactly~\eqref{eq:HC}.

\subsection{A coordinate transformation for the nonad}\label{sec:nonad}
Here $\Omega$ is the affine plane of order three. We first record the data from D.4, equations (63)--(65), B.3 and the equality reduction in $\supp$, Section 7.3. The two exterior triangle projections have ranks zero and one, in some order. The rank-one projection uses the same triangle vertex in all nine cells. There are 48 vectors in twelve full binary cells and nine further vectors, one per point. In the $u$ normalization they have the form
\begin{equation}\label{eq:non}
 Z_L+\sum_{i\in L}\epsilon_i h_i,\qquad
 A_i+\eta_i h_i\quad(i\in\Omega),
\end{equation}
where $h_i$ are orthogonal of square $1/2$ and perpendicular to all means. All signs are $\pm1$. The four words on a line $L$ form a parity class. Indeed, two words differing in one position are incompatible, and two opposite words admit no third word. Within a parallel class orient the three $Z_L$ to sum to zero. They form a unit equilateral triangle, and the four triangle planes are orthogonal. The other means have Gram data
\begin{equation}\label{eq:aff}
 \ip{A_i}{A_j}=(3\delta_{ij}+1)/2,\qquad
 s_L(i)=2\ip{A_i}{Z_L}\in
 \begin{cases}\{0\}&i\in L,\\ \{-1,1\}&i\notin L.\end{cases}
\end{equation}
In fact $A_i$ is the sum of the common triangle vertex and the mean in (63), divided by $\sqrt2$. The $Z_L$ lie in the span of the differences of the $A_i$, so that $\sum_i s_L(i)=0$. Consequently
\begin{equation}\label{eq:Z}
                        Z_L=\frac13\sum_i s_L(i)A_i .
\end{equation}

\begin{lemma}\label{lem:rows}
One can label $\Omega$ by $(r,j)\in\Fthree^2$, orient each parallel triple, and choose $d_r\in\{\pm1\}$ so that, using the representatives $0,1,-1$ for $\Fthree$,
\[
 s_{r=k}(r,j)=r-k,\qquad
 s_{j=mr+k}(r,j)=d_r(j-mr-k).
\]
The expressions on the right are read in $\Fthree$ and then lifted to signs.
\end{lemma}
\begin{proof}
In a parallel class $C$, use any linear form $\ell_C$ whose fibers are its lines. For each point $i$, the three values of $s_L(i)$ in that class sum to zero, and vanish precisely on its line. Thus they are the lifts of $\ell_C(i)-k$ times a sign $d_C(i)$ independent of $k$.

The projection of $A_i$ onto the eight triangle dimensions differs from $A_i$ by the common mean $\overline A$ of square $2/3$. The unit triangle has frame operator $3I/2$. For distinct $i,j$ the sum of $s_L(i)s_L(j)$ over all twelve lines is therefore $6(1/2-2/3)=-1$. If $C$ is the class joining the points, this reads
\[
        2d_C(i)d_C(j)-\sum_{D\ne C}d_D(i)d_D(j)=-1 .
\]
Their four signs either agree everywhere or differ in three places, including $C$. Three different sign words are impossible, since any two distinct words would have odd Hamming distance. If there are two words, take their unique common coordinate as the row class. All points on one row have the same word, because a difference must include the joining class. With a single word any class works. Use linear coordinates with the rows $r=k$. Orient each of the four mean triples so that a fixed initial word has all signs positive, using $r$ and $j-mr$ as the linear forms. This gives the claim.
\end{proof}

\begin{lemma}\label{lem:embed}
Every system of the form~\eqref{eq:non} with the preceding data belongs to family {\rm (L)}.
\end{lemma}
\begin{proof}
Index the three six-coordinate blocks by $r\in\Fthree$. In block $r$ label the six simplex vertices by $(j,+),(j,-)$ for $j\in\Fthree$. Write them as
\[
             b_{rj}\pm h_{rj},\qquad
 b_{rj}=\tfrac12(e_{j,+}+e_{j,-})-\tfrac16\one,\quad
 h_{rj}=\tfrac12(e_{j,+}-e_{j,-}).
\]
The coordinate vectors in this display belong to block $r$. Identify $h_i$ with $h_{rj}$ and take three additional orthogonal vectors $g_r$ of square $1/2$. Define
\[
           A_{rj}=d_r(b_{r,j+1}-b_{r,j-1})+g_{r+1}+g_{r-1}.
\]
This realizes~\eqref{eq:aff} for the $A_i$. Indeed, the three cyclic differences in a block have square one and mutual inner product $-1/2$. Different blocks share just one $g$ term. The nine $A_i$ are independent, and~\eqref{eq:Z} now fixes every $Z_L$.

For a row $r=k$ the differences telescope and $Z_L=g_{k-1}-g_{k+1}$. For a nonrow line $j=mr+k$, the $g$ terms sum to zero and the $d_r$ signs cancel. In each block the identity
\[
 \frac13\sum_{j\in\Fthree}[j-a](b_{r,j+1}-b_{r,j-1})=-b_{ra}
\]
uses the signed lift $[\,\cdot\,]$ and $\sum_j b_{rj}=0$. Thus $Z_L=-\sum_r b_{r,mr+k}$.

Reverse the nonrow vectors. Each is now a sum of one simplex vertex from each block. Compatibility makes their 36 index triples a Latin square. For a row, the signed sum of its three $h$ terms is a triple of simplex vertices, one from each pair. Finally $d_r(b_{r,j+1}-b_{r,j-1})+\eta_i h_{rj}$ is also a triple. It takes one vertex at $j$ and both vertices from one of the other pairs, since $\sum_j b_{rj}=0$. These give four row vectors and three point vectors in each block. Their extra coordinates are the difference and the sum of the two other $g$ vectors. Relabeling $g_0,g_1,g_2$ as $f_1,f_2,f_3$ proves~\eqref{eq:HC}.
\end{proof}

\begin{proof}[Proof of Theorem~\ref{th:families}]
Proposition~\ref{prop:three} and the identifications above exhaust the possibilities. They are disjoint by the opposite strong maximality conclusions of~\cite[Theorem 8.4]{LMTY} and~\cite[Theorem 8.1]{MSY}. The lattice calculation below also separates them.
\end{proof}

\paragraph{Six summands in the nonad.}
The coordinates~\eqref{eq:non} give a direct short-vector certificate, avoiding the membership search in $\supp$, Section 7.3. Write $\delta_L$ for the product of the three signs in the parity class on $L$. Two parallel classes have the same product of their three $\delta_L$. View them as rows and columns. At any chosen point $p$ require the row and column signs to agree, and elsewhere require them to be opposite. The nine row signs must realize the prescribed row products and the resulting column products. Their total products agree because eight signs were reversed. Choose the top left $2$ by $2$ signs arbitrarily and complete the margins. The last corner is consistent. Adding the corresponding six $v$ vectors cancels both mean triples and leaves $\pm2\sqrt2h_p$ of square four.

\section{Switching lattices and shortest vectors}\label{sec:root}

Write $\disc D$ for the determinant of the Gram matrix of a lattice basis of $D$. The connection with shortest vectors follows from
\begin{equation}\label{eq:even}
 K_X=\WX\cap\rho^\perp
   =\left\{\sum_i n_i u_i:\ n_i\in\ZZ,\quad\sum_i n_i\equiv0\pmod2\right\}.
\end{equation}
Indeed the $\rho$ coordinate in~\eqref{eq:W} can be canceled exactly for these sums. The Gram entries of the $v_i$ give
\begin{equation}\label{eq:parity}
 \left\|\sum_i n_i v_i\right\|^2\equiv\left(\sum_i n_i\right)^2\pmod4.
\end{equation}
In particular the vectors of square four in $\MX$ correspond bijectively to the roots of $K_X$, meaning its vectors of square two. Moreover
\[
 [\WX:K_X\oplus\ZZ\rho]=2,\qquad
 [\MX:\sqrt2K_X]=2,\qquad
 \disc\MX=2^{17}\disc\WX .
\]

\subsection{The edge lattice}
The switching lattice of~\eqref{eq:edge} is the lattice $\Lambda$ of~\cite[Lemma 7.2]{LMTY}. Over the root lattice $A_9^2\oplus A_1$ its glue is generated by $(1,2,1)$ in cyclic coordinates modulo $(10,10,2)$. We give an alternative proof of generation to show explicitly how the twelve blocks constrain the edge coloring.

Work modulo the integer span of all $u_i$ in $\rho^\perp$, writing $P_c,Q_i$ for the classes of the two simplices. Then $P_{c(ij)}+Q_i+Q_j=0$ and the sum on each simplex is zero. As in $\supp$, Section 7.3, each perfect color satisfies $5P_c=0$, and at least five colors are perfect by edge counting. Their union has minimum degree at least five and is connected. The $5Q_i$ alternate in sign on it, so are constant if it has an odd cycle. In the bipartite case the union is $K_{5,5}$. Each remaining color has two edges within each part. If $5Q_i$ takes the values $t,-t$, then $5P_c=2t=-2t$ on every remaining color. Hence $4t=10t=0$, using the sum of the colors, and again $5Q_i$ is constant.

Summing at a vertex gives $8Q_i=P_{m(i)}$ for its missing color. Vertices with the same missing color have equal $Q_i$, since their difference is killed by 5 and 8. Each color is missed an even number of times. Therefore every $Q$ multiplicity is even. Every perfect color acts by a reflection $q\mapsto-P_c-q$ on this multiset. If all these reflections coincide, each vertex has at least five neighbors with the prescribed reflected value, so that value occurs at least six times. The reflection is a bijection on the support, forcing a single value.

Otherwise two reflections give a nonzero translation of order five, since their difference is killed by five. The ten vertices then give five values, each twice, indexed by $\FF_5$ along the orbit. Edges of a given index sum have the same $P$ value, and the five sums yield five distinct values. Each sum occurs on nine edges, so each needs at least two colors and hence exactly two. Thus the ten colors also have five equally spaced values, each twice.

For a five-subset $B$, $\sum_{c\in B}P_c=0$ forces a common index sum modulo five. That sum is zero because the five values belong to a translate of a group of order five and at least one is killed by five. A block either takes one color of each index or takes two whole pairs and one singleton. Indeed, a block containing just one whole pair replaces one missing index by a different index and cannot have sum zero. In the second case, if the singleton index is $a$, the two doubled indices sum to $2a$. The two possible choices of the doubled indices are complementary on the other four indices. Up to taking complements there is at most one block for this $a$, since two with the same doubled indices share four elements. This gives at most five blocks. The transversal blocks likewise number at most five by the five-sign bound of Lemma A.2 of $\supp$. Equivalently, orient the binary words to have even weight, translate one to zero and obtain two-subsets of a five-set meeting pairwise in one point. There are at most four such two-subsets. This contradicts the required twelve blocks.

Consequently all $Q_i$ coincide. At least nine colors occur, so their $P_c$ coincide as well. The tenth is the same by centering and $5P_c=0$. The simplex differences are thus in the integer span of the $u_i$ and, by~\eqref{eq:parity}, in $K_X$. They generate both $A_9$ factors. The edges have glue $(1,2,1)$ and the blocks $(5,0,1)$, its fifth multiple. This proves the description of $\WX$.

The glue has order ten, so $\disc\WX=10^2\cdot2/10^2=2$. The least square in class $k$ of $A_{m-1}^*/A_{m-1}$ is $k(m-k)/m$ for $0\le k<m$, by balancing the integral coordinates. It follows that each of the nine nonzero glue classes has minimum at least three. Thus the root system of $K_X$ is $A_9^2$.

\subsection{A quotient of the Latin square relations}
Put $D=A_5^3\oplus A_1^4$, using the roots $2f_i$ for $0\le i\le3$. Define $L$ by adjoining to $D$ the following glue classes, with the four binary coordinates in order $1,2,3,0$:
\begin{align*}
 \beta_0&=(1,1,1\,|\,0,0,0,1),&
 \beta_1&=(3,0,0\,|\,0,1,1,1),\\
 \beta_2&=(0,3,0\,|\,1,0,1,1),&
 \beta_3&=(0,0,3\,|\,1,1,0,1).
\end{align*}
This is the lattice of~\cite[Section 3]{MSY}. Its first three displayed generators have independent orders $6,2,2$, and $\beta_3=3\beta_0-\beta_1-\beta_2$. Every generator is represented in $\WX$, so $\WX+D=L$. In particular $\disc L=6^3 2^4/24^2=6$. All nonzero glue classes have minimum at least three. To check this use the class minimum just given on
\[
 (a+3b,a+3c,a\,|\,c,b,b+c,a+b+c),
 \qquad a\bmod6,\quad b,c\bmod2 .
\]
For $a=0,1,2,3,4,5$ the minima over $b,c$ after omitting zero glue are $3,3,4,3,4,3$ respectively.

\begin{lemma}\label{lem:quot}
The quotient $L/\WX$ is cyclic of order one or three. In the second case, in each simplex the six symbol classes modulo $\WX$ occur in three pairs, and none of the roots $2f_1,2f_2,2f_3$ belongs to $\WX$.
\end{lemma}
\begin{proof}
Write $A,B,C$ for the three multisets of simplex classes in the ambient additive group modulo $\WX$. For every $a\in A$ we have the multiset identity
\[
                         a+B=-f_0-C .
\]
Let $H_A$ be generated by differences within $A$, and define $H_B,H_C$ similarly. The identity gives $H_B=H_C$ and its cyclic versions give equality of all three groups. Call the common group $H$. Differences from $A$ stabilize $B$ by translation, and similarly for all three. Each multiset is therefore a single coset of $H$ with constant multiplicity $6/d$, where $d=|H|$ divides six.

Choose a Latin entry with classes $a,b,c$. Centering gives $6a=6b=6c=-(6/d)\sum_{h\in H}h$. Their sum is $-6f_0=0$. For $d=2$ or 6 the sum of the elements of $H$ is its unique involution, and $6/d$ is odd. This is impossible. Thus $d=1$ or 3.

Comparing an entry from each sign in~\eqref{eq:HC} shows that $2f_t$ has class in $H$. All three $t$ occur. Since $\WX+D=L$ and $2f_0\in\WX$, the quotient is $H$.

Suppose $d=3$. In one simplex identify $H$ with $\Fthree$ and give the symbols labels in $\Fthree$ after subtracting a base class. By Lemma~\ref{lem:stars}, the four stars of $K_4$ have equal label sums. Adding the equations for two vertices and subtracting the other two shows that opposite edges have equal labels. The three opposite pairs have distinct labels since each label occurs twice. Each star has sum zero. A path takes both edges of one pair and an edge of another, so has nonzero sum. Comparing the two signs therefore gives a nonzero class for $2f_t$.
\end{proof}

If $d=1$, the roots of $K_X$ form $A_5^3\oplus A_1^3$. If $d=3$, only the within-pair differences in each simplex survive, giving $A_1^9$. The discriminant is $6d^2$. This gives a direct argument for the lattice alternatives in~\cite[Theorem 7.4]{MSY}, without its enumeration of Latin square representatives.

\begin{lemma}\label{lem:c}
When $d=3$, one can order the blocks and their coordinates so that
\[
 \WX=L_{54}=\{x\in L:\ip xc\equiv0\pmod3\},
\]
where $c_5=(0,1,-1,0,1,-1)$ and
\[
 c=(c_5,c_5,c_5\,|\,2f_1,2f_2,2f_3,0).
\]
In this notation each of the last four entries specifies the vector in that one-dimensional factor.
\end{lemma}
\begin{proof}
Choose an isomorphism of $L/\WX$ with $\Fthree$. Reverse each $f_j$ as needed to give $2f_j$ image $2$ for $j=1,2,3$. This preserves $L$. Label each simplex by the classes just constructed, ordering its symbols by $c_5$. Pairing with $c$ now gives the quotient map on $D$. It is integral on $L$ by the displayed glue generators. For any triple family, the two maps agree on its entries because the difference of the maps vanishes on $D$ and the remaining class has order two. The labels of one simplex can all be translated by a common residue without changing any difference. Choose this translation to make one Latin entry have sum zero. Reorder symbols within that simplex accordingly. The maps agree on $\beta_0$ as well and hence on $L$.
\end{proof}

\subsection{Realization and the minimum}
Both Latin alternatives occur. Use symbols $0,\ldots,5$, let $i+j+k=0\bmod6$, and in all three blocks choose
\[
\begin{array}{c|l}
\epsilon=-1&012,\ 045,\ 135,\ 234\\
\epsilon=+1&013,\ 025,\ 124 .
\end{array}
\]
These triples satisfy the intersection rules. All generators are orthogonal modulo three to the $c$ of Lemma~\ref{lem:c}, so $d=3$. To obtain $d=1$, interchange symbols 0 and 1 in the first coordinate of the Latin entries alone. Any three label lists giving constant sum on the original Latin square are translates of one homomorphism $\ZZ/6\ZZ\to\Fthree$. Indeed comparing $(i,j,k)$ and $(i+1,j-1,k)$ makes the successive differences constant and equal, and likewise in the third coordinate. For a nonconstant homomorphism the pairs differ by three. The transposition changes these pairs in the first coordinate, contradicting the pairing forced by the unchanged four stars.

\begin{proof}[Proof of Theorem~\ref{th:shell}]
Each row gives a root in $K_X$, hence square four in $\MX$. By~\eqref{eq:parity} the only smaller positive square is one. We recall the exclusion from $\supp$, Section 9.1. A vector $y$ of square one has odd inner products with all $v_i$, of absolute value at most $\sqrt5$. Orient to obtain $\ip{v_i}y=1$. Then the Gram matrix of the $v_i-y$ has the form $4I-2A$ with $A$ a graph adjacency matrix. Positivity gives $\lambda_{\max}(A)\le2$. Since $A$ is nonnegative, every eigenvalue has absolute value at most two. The Gram matrix has trace 228 and norm at most eight, impossible in dimension 17. This proves the minimum and the counts in Table~\ref{tab:main}.

If all 57 lines were represented by shortest vectors of a common lattice, rescaling that lattice would make their squares five. It would contain $\MX$, a contradiction. The matching construction of size 56 is recorded in~\cite[table preceding Conjecture 3.1]{M} and~\cite[Theorem 6.12]{DLY}.
\end{proof}

\begin{corollary}\label{cor:noembed}
No system of 57 equiangular lines in dimension 18 embeds in the classical 276-line system.
\end{corollary}
\begin{proof}
Use the paired Leech realization in~\cite[Section 6.5]{DLY}. A combination $y=\sum_i n_iv_i$ of square four has even coefficient sum by~\eqref{eq:parity}. Thus $y/\sqrt2=\sum_i n_ia_i-(\sum_i n_i)w/2$ would be a Leech vector of square two.
\end{proof}

\section{Extensions in one more dimension}\label{sec:ext}

For a fixed system $X$, call $y$ in the real span of $\WX$ feasible if
\begin{equation}\label{eq:feas}
 \ip y\rho=1,\qquad y^2\le3,\qquad
              \ip y{x_i}\in\{0,1\}\quad(1\le i\le57).
\end{equation}
Here and below these are oriented projections. The inequalities imply $y\in\WX^*$, the dual of $\WX$. Equality $y^2=3$ would give a new line in dimension 18, contrary to~\cite[Theorem 3.1]{DLY}. For a unit vector $e$ perpendicular to the real span of $\WX$, an additional affine representative may therefore be written
\begin{equation}\label{eq:height}
                         y+\sqrt{3-y^2}\,e.
\end{equation}
We always take the positive sign, replacing a new affine representative $x$ by $\rho-x$ if necessary. Thus the two projections $y$ and $\rho-y$ may both be relevant. The vectors in~\eqref{eq:height} for two candidates must have inner product zero or one. Conversely these pairwise tests suffice by~\eqref{eq:W}.

\begin{proposition}\label{prop:feasible}
For a Latin system the complete numbers of feasible vectors are
\[
\begin{array}{c|rr}
             & y^2=5/2&y^2=7/3\\\hline
 \disc\WX=6  &36&0\\
 \disc\WX=54 &90&108 .
\end{array}
\]
Within each row the configuration of feasible vectors, with $\rho$ distinguished, is independent of the chosen Latin system up to isometry.
\end{proposition}
\begin{proof}
We first give the dual calculation and then justify why the tests are uniform. Write a vector in $L^*$ with $\rho$ pairing one as three $A_5^*$ components of classes $k_i\in\{0,\ldots,5\}$ together with $\sum_{i=1}^3 z_if_i+f_0$, $z_i\in\ZZ$. Pairing with the four glue generators gives
\begin{equation}\label{eq:congruence}
       \sum_i k_i\equiv3\pmod6,\qquad
       k_i+z_j+z_l+1\equiv0\pmod2\quad(\{i,j,l\}=\{1,2,3\}).
\end{equation}
When $\disc\WX=54$, the dual is $L^*+\ZZ c/3$ by Lemma~\ref{lem:c} and the index. Take $t=0$ for $L^*$ and $t=0,\pm1$ for $L_{54}^*$. The general components are
\begin{equation}\label{eq:dual}
 y_i=m_i-\frac{k_i}{6}\one+\frac{t}{3}c_5,\qquad
 \sum_j m_{ij}=k_i,\qquad
 y_{\rm tail}=\sum_i(z_i+2t/3)f_i+f_0 ,
\end{equation}
with integral $m_{ij}$. The bound $y^2<3$ leaves less than $5/2$ outside $f_0$. Thus $-1\le m_{ij}\le2$ and $-2\le z_i\le2$.

\paragraph{The unshifted coset.}
At $t=0$ the only possibilities are
\[
                       p_{i,I}\pm f_i+f_0,\qquad |I|=3 .
\]
Indeed, three odd class labels cost at least $3(5/6)$ in the simplex factors. With one odd label, at least one $z_j$ is odd, leaving less than two for the simplex factors. An odd and a nonzero even class already cost $5/6+4/3>2$. Thus the odd class is three and only its corresponding tail coefficient is nonzero. A candidate is feasible exactly when $I$ is outside the seven used complementary pairs in block $i$, by~\eqref{eq:subset}. This leaves $3\cdot6\cdot2=36$.

For later use, the three unused complementary pairs have a common description. Regard the symbols as edges of $K_4$ as in Lemma~\ref{lem:stars}. Of the ten complementary pairs, four are stars paired with their complementary triangles. The other six are paths, two pairs for each choice of the opposite pair containing the middle label. Two paths with the same end edges meet in at least two points. In fact the three selected paths must take one choice for each of the three opposite pairs, as we now verify.

Write the opposite pairs as $A,B,C$. A path is specified by its entire end pair, say $A$, and a middle label in one of $B,C$. Two selected paths cannot have the same end pair. If one uses $A$ with middle in $B$ and one uses $B$ with middle in $A$, they meet twice. Thus the three choices direct a cycle on $A,B,C$. The unused path pairs correspond to the other choice of middle label for each of these three types, up to complementation. In particular they have representatives meeting pairwise in one point. Permuting the pairs and exchanging the two labels within each pair makes the unused pairs identical for all systems.
 
\paragraph{The two shifted cosets.}
Assume $d=3$. By the isometry $y\mapsto\rho-y$ on the affine hyperplane it suffices to take $t=1$. The minima of $36\|y_i\|^2$ at the six classes, with the number of minimizing lists, are
\[
\begin{array}{c|rrrrrr}
k_i&0&1&2&3&4&5\\\hline
\text{minimum}&16&22&16&22&16&22\\
\text{multiplicity}&1&2&1&2&1&2 .
\end{array}
\]
Every other value increases by at least 24. These entries follow by choosing six integers in $\{-1,0,1,2\}$ of sum $k_i$ in~\eqref{eq:dual}. For an even class the six coordinates multiplied by six are $2,2,0,0,-2,-2$ in some order. For an odd class they are $3,-3,1,1,-1,-1$. The $3,-3$ occupy the two positions labelled $(k_i-3)/2\bmod3$ by $c_5$. Each of the other two labels carries a constant value.

For the tail, a fixed parity of $z_i$ gives the minimizing coefficients $2/3$ or $-1/3$, contributing 8 or 2 in the same scale. The next choice costs at least 24 more. Including the fixed contribution 18 of $f_0$,~\eqref{eq:congruence} gives the following complete table for $t=1$. In its last two rows the odd class is at $i$, and the other two positions are $j,l$.
\begin{center}\small
\begin{tabular}{@{}lccrr@{}}
\toprule
Odd classes&Tail coefficients at $i,j,l$&$36y^2$&Before tests&After\\
\midrule
Three &$(-1,-1,-1)/3$&90&72&0\\
One &$(-1,2,2)/3$&90&54&27\\
One &$(2,-1,-1)/3$&84&54&54\\
\bottomrule
\end{tabular}
\end{center}
There are nine class triples in the first row, with two choices per block. For each of the last rows there are three choices of $i$, nine class triples for each $i$, and two choices in block $i$. The available margin is always less than 24.

To check the first row, the three labels of the extreme positions sum to zero modulo three. In the Latin square the symbols of these three labels form a Latin square of order two. Indeed the label equation forces the third label once the first two are fixed. Such a square takes one parity class of the binary cube. Hence either the triple of the three positive extremes or its opposite occurs. The resulting absolute inner product with $u$ is $3/2$, excluding the candidate.

With one odd class the absolute contribution against a Latin entry is at most $1/2+2/3<3/2$. Since the affine pairings are integral, this suffices. In a triple family of an even block the absolute contribution outside $f_0$ is at most $2/3+2/3<3/2$. In the odd block the simplex part is at most $5/6$ in absolute value. A failure is possible only in the middle row and only when the two signs agree. The four stars have opposite signs, since their label sum is zero and they pair to zero modulo three with $c$. The three paths have equal signs, oriented as $(+,+)$, and label sum one. Here we complement the triple when reversing a representative to make its first sign positive.

Let $a$ be the label of the position of the positive extreme in the odd block. The two positions carrying $1/6$ have label $a-1$. The only failing triple is the positive extreme together with these two positions, since exactly then the contribution is $5/6+2/3=3/2$. The three paths use each doubled label once and the singleton label is forced by the sum one. Exactly one of the two choices of extreme therefore fails. This proves the column of counts. The exchange of the two symbols in each equal-label pair independently normalizes the three singleton choices in each block. These exchanges preserve $c$, and the unused complementary pairs are thereby fixed as well. The first-row argument works for either parity of every order-two Latin square. This proves the isometry assertion and the proposition.
\end{proof}

\subsection{Simultaneous extensions and maximality}\label{sec:sim}
Here we also count all inclusion-maximal extensions for a fixed embedding of $X$ in $\RR^{19}$. We distinguish different sets of lines in that space, without taking a quotient by isometries. The positive height convention in~\eqref{eq:height} gives one representative per new line.

\begin{lemma}\label{lem:twelve}
Suppose there are two lists of three mutually orthogonal vectors of square two, with cross Gram matrix $2I_3-J_3$, where $J_3$ is the all-ones matrix. From the twelve signed vectors select a set with all pairwise inner products in $\{0,-1\}$. The numbers of inclusion-maximal selections of sizes three and four are $4$ and $18$, respectively. There are no other sizes.
\end{lemma}
\begin{proof}
At most one sign per direction is allowed. A selection using just one list must take all three to be maximal. It cannot be extended to the other list precisely when its signs are constant. This gives four selections. If both lists occur and one contributes a single vector, that vector forces a unique sign on each member of the other list. This gives twelve selections of type $1+3$ or $3+1$, since no two columns of the cross matrix are proportional. For type $2+2$, the four entries of the corresponding minor must have positive product. This holds precisely for equal row and column index sets. Each of the three minors admits two choices of signs. No larger selection is possible.
\end{proof}

\begin{proposition}\label{prop:maximal}
For a fixed Latin system, the counts of inclusion-maximal extensions in $\RR^{19}$ by the total number of lines are
\[
\begin{array}{c|rrrr}
 \disc\WX &66&67&68&69\\\hline
 6&64&864&3888&5832\\
 54&3298&3456&15552&23328 .
\end{array}
\]
There are no other sizes.
\end{proposition}
\begin{proof}
Write $w=y-f_0$ and $q=y^2$. The heights $\sqrt{1/2}$ and $\sqrt{2/3}$ cannot mix, because the projected inner products are rational. For equal heights, the test is
\begin{equation}\label{eq:adj}
                 \ip{w}{w'}+7/2-q\in\{0,1\}.
\end{equation}

\paragraph{The unshifted candidates.}
In each block $i$ choose representatives $T_{ia}=p_{i,I}$ of the three unused complementary pairs meeting pairwise in one point, with $a\in\Fthree$. The 36 centered projections are
\[
             \pm C_{ia},\quad\pm D_{ia},\qquad
             C_{ia}=T_{ia}-f_i,\quad D_{ia}=T_{ia}+f_i .
\]
Each block is exactly Lemma~\ref{lem:twelve}, with lists $C,D$. Distinct blocks are orthogonal. Thus the generating polynomial by the number of added lines is
\[
                             P(z)=(4z^3+18z^4)^3.
\]
This proves the first row.

\paragraph{Coordinates for the other candidates.}
Assume $d=3$ and use the labels of Lemma~\ref{lem:c}. Let $T_{ia}$ take both symbols of label $a-1$ together with the symbol of label $a$ omitted by the corresponding selected path. Thus these triples are the unused representatives above. Write $T'_{ia}$ for the triple obtained by changing just that singleton. Let $E_{ia}$ have coordinate $[b-a]/3$ on both symbols of label $b$ in block $i$, and zero elsewhere, where brackets denote the signed lift. Within a block omit $i$ and let $T^*,T^{**}$ each denote either choice. Directly,
\begin{align*}
 \ip{E_a}{E_b}&=\tfrac23\delta_{ab}-\tfrac29,&
 \ip{E_a}{T^*_b}&=\tfrac13-\delta_{ab},\\
 \ip{T^*_a}{T^{**}_b}&=-\tfrac12+\delta_{ab}(1+\delta_{*,**}).
\end{align*}
The even minimizing list of class $2a\bmod6$ is $E_{ia}$ and the odd one of class $2a+3\bmod6$ is $E_{ia}+T^*_{ia}$. At square $5/2$ only the unprimed singleton survives. The class condition in~\eqref{eq:congruence} puts the three labels in
\[
 \mathcal H=\{\alpha\in\Fthree^3:\alpha_1+\alpha_2+\alpha_3=0\}.
\]
Two label triples agree in $m=0,1$ or 3 positions. They agree in zero or three precisely when they belong to the same coset of $\langle(1,1,1)\rangle$ in $\mathcal H$.

\paragraph{Square $5/2$.}
Put $F=f_1+f_2+f_3$. The shifted projections after centering are
\[
  \pm V_{i\alpha},\qquad V_{i\alpha}=B_\alpha+C_{i,\alpha_i},
  \qquad B_\alpha=\sum_r E_{r,\alpha_r}+\tfrac23 F .
\]
We have $\ip{B_\alpha}{B_\beta}=2m/3$,
$\ip{B_\alpha}{C_{ia}}=-\delta_{\alpha_i,a}$ and
$\ip{B_\alpha}{D_{ia}}=2/3-\delta_{\alpha_i,a}$. Thus a shifted choice excludes every $D$ and confines all shifted choices to one coset. Together with the unshifted case this gives four possible sets of candidates, sharing exactly the signed $C$ vectors.

For a fixed coset, group its candidates by $\alpha$. At each $\alpha$ the two lists are
\[
            (C_{i,\alpha_i})_{i=1}^3,\qquad
            (V_{i\alpha})_{i=1}^3 .
\]
The three groups are orthogonal and each is Lemma~\ref{lem:twelve}. Indeed, the cross inner product is $2\delta_{ij}-1$ and distinct $V$ in a group have inner product $2-1-1=0$. Every $C$ occurs once since each coordinate ranges over the field. A maximal choice involving any vector outside the common part therefore contributes to precisely one of the four polynomials $P$. For each polynomial eight maximal choices use only $C$, with constant signs on each of its three groups. To be maximal in all four, the signs on the nine $C_{ia}$ must be constant both for fixed $i$ and along the triples $(i,\alpha_i)$ of a coset. This gives just two choices. Hence the polynomial for this height is
\[
                         4P(z)-30z^9 .
\]

\paragraph{Square $7/3$.}
Here the centered candidates are
\[
 \pm U^*_{i\alpha},\quad U^*_{i\alpha}=
          \sum_r E_{r,\alpha_r}-\tfrac13 F+T^*_{i,\alpha_i}+f_i .
\]
For two positive choices the left side of~\eqref{eq:adj}, with $e_r=\delta_{\alpha_r,\beta_r}$, is
\[
    1+\tfrac23 m-e_i-e_j+
                         \delta_{ij}e_i(1+\delta_{*,**}).
\]
For opposite choices subtract this expression from $7/3$. The latter is never integral for $m=0,1,3$. At equal signs, integrality again requires a single coset. In each of the resulting six sets, distinct candidates are compatible except for the two choices of singleton with the same $(i,\alpha)$. Thus one chooses one of each of nine pairs, contributing $6\cdot2^9z^9$. Adding this to the previous polynomial proves the second row.
\end{proof}

\begin{proof}[Theorem~\ref{th:ext}, first cases]
For (E) apply~\cite[Theorem 8.4]{LMTY}. For (L) Proposition~\ref{prop:maximal} gives the upper bound and attainment. Concretely, in each unshifted block take one signed $C$ and all three $D$ with the signs it forces.
\end{proof}

\section{Counting isometry classes}\label{sec:count}

The lattice $K_X$ in~\eqref{eq:even} is intrinsic to the lines. Its three possible root systems lead to three different group actions. We use the following elementary fact. An isometry of the $A_{n-1}$ root system, $n\ge5$, acts by a coordinate permutation and a possible overall sign. Indeed, the maximal sets of $n-1$ roots with pairwise inner products one consist of the differences with a common head or a common tail. Their sums are the signed multiples $\pm np_i$. An isometry must take the simplex of the $p_i$ to itself or its negative, by their mutual inner products. Orthogonal components are permuted only among isomorphic components.

\subsection{The edge count}
In family (E) the two factors cannot interchange. Only the first contains a line of the configuration. On an edge, a simplex vertex or a pair sum never equals the negative of another of the same kind. Consequently the two overall signs must agree, and their simultaneous reversal fixes every line.

By~\cite[Lemma 5.4]{LMTY} the twelve unordered partitions form one orbit of size $151\,200$ under the palette group. The stabilizer has order 24 and is the visible $S_4$ on the vertices and directed Hamilton cycles of the example in Section~\ref{sec:models}. The induced palette cycle types and their multiplicities are
\[
                  1^{10}:1,\quad 2^4 1^2:9,\quad
                  3^3 1:8,\quad 4^2 1^2:6.
\]
Thus it suffices to count the proper colorings under $S_{10}\times S_4$, the first factor permuting vertices.

Put the color of $ij$ in positions $ij$ and $ji$ of a square. Each vertex misses exactly one color, which we put on the diagonal. This is a bijection with symmetric Latin squares of order ten. Our symbol group is the above $S_4$, so the usual equivalence classes of symmetric squares do not give the desired orbits. They do give the identity contribution. By McKay and Wanless~\cite[Table 2]{MW} the number of reduced symmetric squares is $130\,025\,295\,912\,960$. Multiply by $10!$ for the full count.

For a cycle type $P=(1^{m_1}2^{m_2}\cdots)$ of degree $n$ put
\[
                         w(P)=n!\Big/\prod_j j^{m_j}m_j! .
\]
For permutations $\sigma,\tau$ of types $P,Q$, let $F(P,Q)$ count squares satisfying $s_{\sigma i,\sigma j}=\tau s_{ij}$. The nonzero entries are as follows.
\begin{center}\small
\begin{tabular}{@{}ccrr@{}}
\toprule
Palette $Q$&Vertex $P$&$w(P)$&$F(P,Q)$\\
\midrule
$1^{10}$&$1^{10}$&1&471835793808949248000\\
 & $2^5$&945&1627560345600\\
$2^4 1^2$&$2^5$&945&2548039680\\
 & $2^4 1^2$&4725&2651848704\\
$3^3 1$&$3^3 1$&22400&4024080\\
$4^2 1^2$&$4^2 2$&56700&102400\\
 & $4^2 1^2$&56700&258048\\
\bottomrule
\end{tabular}
\end{center}

We detail the finite calculation to make the zero entries checkable as well. If $\tau=1$ and $\sigma\ne1$, no vertex can be fixed since its row distinguishes all vertices. No cycle can have length greater than two since two consecutive edges would have equal colors. In type $2^5$, contract the five vertex pairs. Between each two pairs there are two distinct edge orbits. Each color is a matching of these orbits on five vertices, hence has at most two. All twenty orbits must be covered, forcing two per color. Count partitions of the doubled $K_5$ into pairs of disjoint edges by choosing the first remaining edge and trying every disjoint partner recursively. Parallel edges are distinguished. Multiply by $10!$ for the colors. Each contracted vertex misses two colors, assigned in either order to its internal edge and its diagonal orbit. This gives the additional factor $2^5$.

There is a short check on the zero entries for $\tau\ne 1$. Put $h=\operatorname{ord}(\tau)$. By the identity-palette argument $\sigma^h$ is the identity or a fixed-point-free involution. For $h=2,4$ the latter would force all cycles to have length $2h$, impossible on ten points. Moreover whenever $\sigma^j$ has a fixed vertex, the corresponding row identifies the permutation $\sigma^j$ with $\tau^j$ up to conjugacy. Thus for $h=2$ the only types are $2^5$ and $2^4 1^2$. For $h=4$ apply this argument to $\sigma^2$, then to $\sigma$, obtaining $4^2 2$ and $4^2 1^2$. For $h=3$, if $\sigma^3$ were a fixed-point-free involution the cycle lengths would be two or six. A two-cycle is necessary and gives two fixed vertices of $\sigma^2$, whereas $\tau^2$ fixes just one color. Hence $\sigma^3=1$, and a fixed vertex forces type $3^3 1$.

For an independent computational check, for each nonidentity $Q$ run through all 42 partitions $P$ of ten. A single color occupies a matching completed with loops on the uncovered vertices. There are 9496 choices, obtained by pairing the first available vertex with itself or any other available vertex and continuing recursively. For each cycle of $\tau$ of length $h$, choose a matching $M$ for its first color. Keep it precisely when
\[
 \sigma^h M=M,\qquad M,\sigma M,\ldots,\sigma^{h-1}M
                       \text{ are pairwise disjoint}.
\]
Record their union as a set $B$ of $\sigma$-orbits of unordered positions, loops included. Give $B$ weight $b_h(B)$ equal to its multiplicity. Starting with the empty set of weight one, for each successive cycle replace the weights by
\[
             u_{\rm new}(S)=\sum_{B\subseteq S} b_h(B)\,u(S\setminus B).
\]
The weight of the full set is $F(P,Q)$, since every color must occur once in each row. In the program, invariance under $\sigma^h$ is tested first. In each met orbit of length $l$, disjointness requires $h\mid l$ and exactly $l/h$ positions of $M$. This is equivalent to the displayed test. Burnside's lemma gives
\[
      \frac{\sum_{Q} \#(Q)\sum_P w(P)F(P,Q)}{24\cdot10!}
       =\frac{471837467138159001600}{87091200}
       =5\,417\,739\,876\,568 ,
\]
where $\#(Q)$ is the palette multiplicity.

\subsection{Counting Latin presentations}
Let $G$ act on the data in~\eqref{eq:latin}--\eqref{eq:HC} by independent permutations of the six symbols in each block, a simultaneous permutation of the three blocks and their corresponding $f_i$, and independent reversals of the three $f_i$. After each action orient the first tail coefficient in~\eqref{eq:HC} positively, complementing the triple whenever the vector is reversed. We have
\[
                            |G|=720^3\cdot6\cdot8.
\]
All these operations are isometries. If $d=1$, the root system in $K_X$ forces every isometry to preserve the decomposition into three simplex spaces and three axes, up to permutations. The 36 entries are recognized by their nonzero projection onto all three simplex spaces. Their images force the three simplex signs to agree. Modulo global reversal we can take these signs positive. The seven vectors supported on a given simplex identify its missing axis, so the two permutations agree. Thus $G$ gives exactly isometry in this case. For $d=3$ we will remove a multiplicity after counting the $G$-orbits.

For a single block there are 960 possibilities for the seven triples with signs~\cite[Proposition 5.2]{MSY}. This also follows from the star description. There are $6!/4!=30$ star systems, two choices of the star sign, two directed cycles on the three opposite pairs and $2^3$ choices of the middle labels along the cycle. The cycle description was established in the proof of Proposition~\ref{prop:feasible}.

For a cycle of the block permutation $\pi$, follow one block until it returns. Write $P$ for the type of the resulting permutation of its six symbols. Denote the return on the other two tail axes by their signs $(a,b)$ and whether they are interchanged. If they are interchanged the number of fixed seven-sets is zero. Without interchange the only nonzero numbers are
\[
\begin{array}{c|rrr}
(P,a,b)&(1^6,+,+)&(3^2,+,+)&(2^3,-,-)\\\hline
\text{fixed seven-sets}&960&48&192 .
\end{array}
\]
One can verify this table by generating the 960 choices just described. For each of the eleven partitions of six use the permutation with consecutive cycles of those lengths. Replace $I$ by its image. For a vector of sign $\epsilon$, complement the image if the new first sign is negative, namely if $a<0$ without interchange or $b\epsilon<0$ with interchange. The new relative sign is $ab\epsilon$. Count a choice only if all seven images belong to it.

For a cycle of length $h$, a return of type $P$ can be realized in $720^{h-1}w(P)$ ways. Relabeling along the cycle makes all steps except the last identities. For each fixed $\pi$ the following are the nonzero contributions. Here $w$ includes all placements of the indicated types on cycles of equal size. The column $C$ sums, over the eight tail sign choices, the product of the fixed seven-set counts on the cycles. The column $L_0$ counts invariant Latin squares.
\begin{center}\small
\begin{tabular}{@{}ccrrr@{}}
\toprule
$\pi$ & Return types & $w$ & $C$ & $L_0$\\
\midrule
$1^3$&$1^6,1^6,1^6$&1&884736000&812851200\\
 & $1^6,3^2,3^2$&4800&2211840&25920\\
 & $3^2,3^2,3^2$&64000&110592&648\\
$3$ & $1^6$&518400&3840&2880\\
\bottomrule
\end{tabular}
\end{center}
To reproduce $L_0$, take the orbits on the $6^3$ triples under the indicated action. A triple covers its three labeled coordinate pairs. Discard any orbit covering a pair twice. Partition the 108 pairs by the remaining orbits, choosing an uncovered pair and branching over all disjoint orbits covering it. Equal sets of pairs retain their multiplicities. The identity entry can instead be checked one row at a time with the first row and column in order, giving $9408\cdot6!\cdot5!$. A transposition of blocks interchanges the other axes of its fixed block, giving zero. Summing $w C L_0$ with multiplicity two for the last row and dividing by $|G|$ gives
\[
              \frac{719449960218624000}{17915904000}
                       =40\,157\,056
                       \quad\text{$G$-orbits}.
\]

\subsection{Forgetting a parallel class}\label{sec:forget}
For $d=3$ the lattice has only nine orthogonal root directions in $K_X$. We use them to recover the affine plane of Section~\ref{sec:nonad}. This also explains why simply counting the $G$-orbits would give a surplus.

\begin{lemma}\label{lem:plane}
Every Latin system of discriminant 54 can be put in the form~\eqref{eq:non} of Lemma~\ref{lem:embed} with $d_r=-1$ for all $r$. Every assignment of the twelve line parities and the nine point signs occurs. In this form the root directions of $K_X$ are the $h_{rj}$.
\end{lemma}
\begin{proof}
Use Lemma~\ref{lem:c} and label the two symbols of each residue $j$ by $(j,+),(j,-)$. The Latin entries have label sum zero. For each of the nine triples of residues with zero sum, four entries occur and form a parity class on their binary symbols, since every pair of symbols in different blocks occurs once. These nine triples have the form $(mr+k)_{r\in\Fthree}$, giving the nonrow lines of the plane. As in Proposition~\ref{prop:feasible}, the four stars use opposite tail signs and one symbol from each residue. Their binary words are another parity class. They give the row line in each block, up to reversing all four vectors to match the sign convention on $Z_L$. The three paths use equal tail signs, a singleton of residue $j$ and both symbols at $j-1$. Their simplex part is
\[
               b_{rj}+2b_{r,j-1}\pm h_{rj}
                     =b_{r,j-1}-b_{r,j+1}\pm h_{rj}.
\]
This is exactly the point formula for $d_r=-1$. The normalization used here consists of operations of $G$.

Conversely the nine independent parity choices on the nonrow lines give a Latin square, since the third residue and then the third sign are forced by any two symbols. In each row either parity gives four stars, and either singleton at each point gives the required path intersections. The resulting vectors are orthogonal to $c$ modulo three in the affine normalization, so the index is three. The within-pair differences $2h_{rj}$ are precisely the roots up to sign by Lemma~\ref{lem:quot} and the subsequent calculation.
\end{proof}

Use the independent reflections in the $h_i$ to make all point signs positive. These reflections are symbol swaps in $G$. This leaves a sign $\delta_L$ on each of the twelve lines of the plane. An isometry must permute the nine root directions. The supports of the projections onto their span distinguish the point vectors from the line vectors and recover line incidence. Thus the induced permutation belongs to $\operatorname{AGL}(2,3)$. Indeed a collineation preserves parallelism, and after fixing the origin and two basis vectors it fixes their negatives and all intersections of the resulting coordinate parallels.

After an overall sign change, all point vectors are taken to the corresponding positive representatives, since they have mutual inner product $1/2$. This fixes the signs on the images of the $h_i$, and the images of the independent $A_i$ are determined. Conversely every affine permutation $\gamma$ preserves their Gram matrix. For each $L$ the signed functions of Lemma~\ref{lem:rows} with $d_r=-1$ are affine forms lifted from $\Fthree$ with zero set $L$. Hence
\[
          s_{\gamma L}(\gamma i)=\tau_L s_L(i),\qquad
          \tau_L\in\{1,-1\}.
\]
Equation~\eqref{eq:Z} shows that the isometry sends $Z_L$ to $\tau_L Z_{\gamma L}$. Reorienting a line cell when $\tau_L=-1$ changes all three signs of every word. Thus the exact action on the normalized parities is
\begin{equation}\label{eq:action}
                 \delta'_{\gamma L}=\tau_L\delta_L .
\end{equation}

For $G$-equivalence the affine permutation must preserve the row parallel class, because the three root directions in each simplex are on one row. Conversely any such permutation has the form
\[
               (r,j)\longmapsto(ar+b,cj+er+h),
                       \qquad ac\ne0.
\]
It is realized by taking $g_r$ to $g_{ar+b}$, $h_{rj}$ to $h_{\gamma(r,j)}$ and $b_{rj}$ to $[c]b_{\gamma(r,j)}$. This maps $A_{rj}$ as required. When $c=-1$, the action on each simplex is a negative permutation exchanging the two signs within each image pair. Removing the common negative sign on the whole space gives an element of $G$ on the lines. This proves that preserving the row class is exactly the restriction imposed by $G$.

A cycle of lines in~\eqref{eq:action} gives two choices if the product of its signs is positive and none otherwise. The frequencies of the resulting fixed counts are
\[
\begin{array}{c|rrrr|r}
 \text{group order}&0&16&64&4096&\text{orbits}\\\hline
 432&351&48&32&1&16\\
 108&81&12&14&1&48 .
\end{array}
\]
For a direct check, loop over the $3^4$ two-by-two matrices over $\Fthree$, skip singular ones and append each of nine translations. Pull back the twelve forms $r-k,j-mr-k$ and record the matching form up to sign. Negating any chosen forms only conjugates the sign action. For the second row require the upper right matrix entry to vanish. Multiplying the frequencies by their column headings and dividing by the group order gives the last column.

\begin{proof}[Proof of Theorem~\ref{th:count}]
The three discriminants are intrinsic and separate the counts. The calculation for (E) gives the first row. Of the $40\,157\,056$ presentation orbits in (L), exactly 48 have discriminant 54 and collapse to 16 isometry classes. The remaining $40\,157\,008$ are already isometry classes. Addition proves the theorem.
\end{proof}

\begin{corollary}\label{cor:spectra}
Within family {\rm (L)}, $20\,078\,496$ isometry classes have five distinct Seidel eigenvalues and $20\,078\,528$ have seven. All sixteen classes of discriminant 54 are in the first group.
\end{corollary}
\begin{proof}
Let $s_i$ be the sign of the four stars in block $i$ and $s=s_1s_2s_3$. The product is $G$-invariant. For fixed unsigned triples and Latin entries, vary the three star signs, reversing the path sign in the same block. Write $H=\sum v_iv_i^{\mathsf T}$ in an orthonormal basis adapted to the simplex and tail spaces. Each block contributes a term affine in its own sign, and the Latin entries contribute only to the simplex spaces. In the three unit tail directions $\sqrt2 f_i$, the tail submatrix has diagonal 14 and off-diagonal entries $s_i$ in positions complementary to $i$, since $4-3=1$.

The triangle on the three tail axes contributes $6s$ to $\operatorname{tr}H^3$. All other terms involving only tail axes are constant. For the remaining terms consider a closed walk of length three in the block matrix. Distinct simplex spaces have zero cross block, by the Latin property. A term visiting a simplex and the tail can use a tail entry only between the two axes belonging to that simplex. The cross block from the simplex to the tail is supported on these axes, and changing $s_i$ simply reverses its second column and the corresponding off-diagonal tail entry. Such terms are independent of all signs. Thus
\[
                         \operatorname{tr}H^3=c_0+6s,
\]
where $c_0$ is independent of the signs. By~\cite[Corollary 6.3]{MSY} there are only two spectra. Adding five to the Seidel eigenvalues and summing cubes gives $76293$ for the five-eigenvalue case and $76305$ for the seven-eigenvalue case. Therefore $s=-1$ gives the first and $s=1$ the second.

The two signs contribute equally to the presentation count. For an even block permutation, changing all relative signs $\epsilon$ in the three seven-sets commutes with the action, since the cyclic order of the two tail indices is preserved. This pairs fixed presentations of opposite products. Odd block permutations have no fixed presentation. The two counts are therefore both $40\,157\,056/2$. The correction of $48-16$ affects only $s=-1$, by Lemma~\ref{lem:plane}.
\end{proof}

\section{Extensions in arbitrary dimension}\label{sec:higher}

The difference between the two Latin lattices becomes visible as soon as the orthogonal complement has dimension two. We first determine all pairwise restrictions on the components in this complement. They will give both the maximum size and a count of the maximal extensions.

\subsection{A description by points and pairs}

Write a new centered representative as $w+h$, where $w=y-f_0$ lies in the original $18$-space and $h$ lies in its orthogonal complement. Proposition~\ref{prop:feasible} applies in every dimension, by orthogonal projection. The exact conditions are
\begin{equation}\label{eq:heightall}
 h^2=5/2-w^2,\qquad
 \ip h{h'}\in\{-1/2,1/2\}-\ip w{w'}.
\end{equation}
Choose one $w$ from each opposite pair and allow both orientations of $h$. No projection can be repeated, since $w^2-h^2\ge 7/6$. Each entry of the height Gram matrix has at most two choices. Hence only finitely many such matrices can occur, regardless of the ambient dimension.

For discriminant 6 all the centered projections are $C_{ia},D_{ia}$ up to sign. Their inner products are integral, so~\eqref{eq:heightall} forces all heights to be collinear. Proposition~\ref{prop:maximal} therefore applies in every positive codimension. In particular each of its maximal extensions is strongly maximal.

Now let $\disc\WX=54$. Use the coordinates of Section~\ref{sec:sim}. Write $p=(i,a)$ for one of nine points, with the three block indices identified with $\Fthree$. Let $R$ be the set of four parallel classes of the affine plane on these points. Denote the rows by $\infty$. Each other class $s$ is a coset of $\langle(1,1,1)\rangle$ in $\mathcal H$, whose three triples $\alpha$ give the lines $\{(i,\alpha_i):i\in\Fthree\}$. Define
\[
 Q_{p,\infty}=2f_i,\qquad Q_{p,s}=B_\alpha
       \quad(s\ne\infty,\ \alpha\in s,\ \alpha_i=a).
\]
Thus $Q_{p,s}$ depends only on the line through $p$ in class $s$. Put $C_p=C_{ia}$ and use the following names for the other projections:
\begin{equation}\label{eq:alltypes}
 A_{p,s}=C_p+Q_{p,s},\qquad
 W_{p,e}=C_p+\sum_{s\in e}Q_{p,s}-F,\quad e\in\binom R2 .
\end{equation}
Here $W_{p,e}$ denotes a vector, whereas $\WX$ denotes a lattice. Each point carries one projection of type $C$, four of type $A$ indexed by the vertices of a $K_4$ on $R$, and six of type $W$ indexed by its edges.

\begin{lemma}\label{lem:allpairs}
These $9+36+54$ vectors represent all the opposite pairs. The squared heights for $C,A,W$ are $1/2,1/2,2/3$, respectively. For two different projections, the possible inner products of the heights are as follows, with $\delta=\mathbf1_{p=q}$.
\begin{center}\small
\begin{tabular}{@{}llr@{}}
\toprule
Projections&Condition&Height inner products\\
\midrule
$C_p,C_q$&&$\pm1/2$\\
$C_p,A_{q,s}$&&$\pm1/2$ if $b_s=0$, else $1/2-\delta$\\
$C_p,W_{q,e}$&&$0$\\
$A_{p,s},A_{q,t}$&$s=t$&$\pm1/2$\\
&$s\ne t$&$-1/6$\\
$A_{p,s},W_{q,e}$&$s\in e,\ p=q$&none\\
&$s\in e,\ p\ne q$&$1/3$\\
&$s\notin e$&$-1/3$\\
$W_{p,e},W_{q,d}$&$e=d$&$-1/3,\ 2/3$\\
&$|e\cap d|=1$&$0$\\
&$e\cap d=\varnothing,\ p=q$&$1/3$\\
&$e\cap d=\varnothing,\ p\ne q$&$-2/3,\ 1/3$\\
\bottomrule
\end{tabular}
\end{center}
Here $b_s$ is one if $p,q$ are on the same line of class $s$, and zero otherwise.
\end{lemma}

\begin{proof}
The projections of type $A$ are exactly $D_{ia}$ and $V_{i\alpha}$. For $e=\{\infty,s\}$, $W_{p,e}$ is the unprimed $U_{i\alpha}$ of Section~\ref{sec:sim}. For its complementary edge it is $-U'_{i\alpha}$. Indeed,
\[
 T_{ia}+T'_{ia}=-3E_{ia},\qquad
 \sum_{s\in R}Q_{p,s}=2f_i+3E_{ia}+2F .
\]
The second identity follows by summing over the three nonrow lines through $p$. At any other block their labels run through the field. Proposition~\ref{prop:feasible} now gives completeness.

The inner products in Section~\ref{sec:sim} give
\begin{align*}
 \ip{C_p}{C_q}&=2\delta,&
 \ip{C_p}{Q_{q,s}}&=-b_s,&
 \ip{Q_{p,s}}{Q_{q,t}}&=
 \begin{cases}2b_s&s=t,\\ 2/3&s\ne t.\end{cases}
\end{align*}
Also $\ip{C_p}F=-1/2$, $\ip{Q_{p,s}}F=1$, $F^2=3/2$ and $\sum_s b_s=1+3\delta$. For example,
\[
 \ip{A_{p,s}}{W_{q,e}}=
 \begin{cases}
  2\delta-b_t+1/6 & e=\{s,t\},\\
  -\delta+b_t-1/6 & R\setminus e=\{s,t\},
 \end{cases}
\]
and
\[
 \ip{W_{p,e}}{W_{q,d}}
   =2\delta-\sum_{s\in e\triangle d}b_s
        +7/6-\tfrac23|e\cap d|.
\]
Substitution in~\eqref{eq:heightall} and the Cauchy inequality give the table.
\end{proof}

\subsection{The three possibilities for the heights}\label{sec:threeheights}

\paragraph{Both $C$ and $A$ occur.}
All heights of types $C$ and $A$ are parallel. A $W$ would have to be perpendicular to one and have nonzero inner product with the other. Thus the extension lies in one extra dimension and has at most twelve new lines.

\paragraph{No $A$ occurs.}
The $C$ heights span at most a line. Partition the six edges into the three pairs $\{e,R\setminus e\}$ of opposite edges. The three corresponding height spaces are mutually orthogonal and perpendicular to the $C$ heights. In each pair reverse the heights of all occurrences of the second edge. After this change all heights in that pair are either equal or make an angle of $120^\circ$, and the two at the same point must differ. There are at most three distinct heights, since the sum of any three distinct ones is zero. Consequently a pair of opposite edges contributes at most nine lines in rank one and eighteen in rank two. Both bounds are attained by using one edge at every point, or both edges with two different directions at every point. The $C$ heights can contribute nine more lines in rank one. In codimension $k$ this gives the sharp bound
\begin{equation}\label{eq:noA}
                        9\min(k,7)
\end{equation}
on the number of new lines in this case. Every integer rank between zero and seven is available by taking orthogonal sums.

\paragraph{An $A$ occurs and no $C$ occurs.}
Four vectors $g_s$ at the vertices of a centered regular tetrahedron have Gram matrix
\[
           \ip{g_s}{g_t}=\tfrac23\mathbf1_{s=t}-\tfrac16 .
\]
Except when just one vertex type occurs with both height signs and no edge occurs, all heights are given, up to an isometry on their span, by
\begin{equation}\label{eq:tet}
       A_{p,s}\longmapsto g_s,\qquad
       W_{p,e}\longmapsto \sum_{s\in e}g_s .
\end{equation}
Heights of a fixed vertex type $s$ are parallel. If another vertex type or any edge occurs, its nonzero inner product with these heights forces identical signs. If just one vertex type occurs alone, its heights may have both signs. This last case contributes at most nine lines. We count its maximal selections in Section~\ref{sec:rooted}.

In the other cases, choose one occurring vertex height $g$. For a pair of opposite edges, orient as in the preceding paragraph so that the inner product of every adjusted height with $g$ is $1/3$. Two distinct adjusted heights $u,v$ would have
\[
    \|u+v\|^2=2/3,\qquad
    \ip g{u+v}=2/3>\|g\|\,\|u+v\|.
\]
Thus each pair has a single adjusted height. All inner products are now forced and are precisely those of~\eqref{eq:tet}. Equal Gram matrices give the required isometry.

At each point $p$ one can therefore select vertices and edges of $K_4$ subject to just two rules. A selected vertex cannot belong to a selected edge, and two opposite edges cannot both be selected. All other pairs, including all pairs at different points, satisfy Lemma~\ref{lem:allpairs} with the heights in~\eqref{eq:tet}. With $0,1,2,3,4$ vertices selected the respective bounds on the number of edges are $3,3,1,0,0$. This proves a bound of $4\cdot9=36$ new lines, attained by taking all four vertices at every point. In codimension two at most two vertex types occur, since any three $g_s$ are independent. At most two pairs of opposite edges occur by orthogonality. Hence at most three lines per point are possible. Two vertices $s,t$ and the edge $R\setminus\{s,t\}$ attain this bound at each point, since the edge height is $-g_s-g_t$.

\begin{proof}[Theorem~\ref{th:ext}, conclusion]
Proposition~\ref{prop:maximal} gives the one-dimensional assertion. For $k=2$ the largest increment in the three cases is $27$. For $k\ge3$ it is the larger of $36$ and~\eqref{eq:noA}. All constructions use just the projection data common to the discriminant-$54$ systems. This proves all the bounds and their attainment.
\end{proof}

\subsection{Counting maximal extensions with the original space fixed}\label{sec:rooted}

We now identify two extensions if an orthogonal map fixing the original $18$-space \emph{pointwise} takes one to the other. We retain all distinctions between projections. For a specified set of projections the height Gram matrix is a complete invariant for this equivalence, since an isometry of subspaces extends to one of the ambient space. In particular, in codimension one we divide the counts of Proposition~\ref{prop:maximal} by two. Reflection acts freely on nonempty extensions because no projection can be repeated.

Let $F_k(z)$ count inclusion-maximal extensions in $\RR^{18+k}$ up to this equivalence, with exponent the number of added lines. Let $F_\ast(z)$ count strongly maximal extensions, identifying extensions in their spans under the same convention. Write
\begin{align*}
 P(z)&=(4z^3+18z^4)^3,&
 L(z)&=2P(z)-20z^9,\\
 T(z)&=(10z^3+5z^4)^9-4^9z^{27},&
 b_j&=[t^j](1+2^8t)(1+2^9t+6^8t^2)^3.
\end{align*}

\begin{theorem}\label{th:polynomials}
For a Latin system of discriminant 6, $F_k=F_\ast=P/2$ for every $k\ge1$. For discriminant 54,
\begin{align*}
 F_1(z)&=2P(z)+1521z^9,\\
 F_2(z)&=L(z)+6\big((z+z^3)^9-z^9\big)+b_2z^{18},\\
 F_3(z)&=L(z)+T(z)+(b_3-8^9+4^9)z^{27},\\
 F_k(z)&=L(z)+T(z)+b_{\min(k,7)}z^{9\min(k,7)}\qquad(k\ge4),\\
 F_\ast(z)&=L(z)+T(z)+2^8\,6^{24}z^{63}.
\end{align*}
In particular the possible total sizes of strongly maximal extensions in the latter case are precisely
\[
              66,\ldots,69,\qquad 84,\ldots,93,\qquad 120.
\]
Exactly six extensions attain 84 lines in dimension 20 under the stated equivalence.
\end{theorem}

\begin{proof}
The first assertion and the formula for $F_1$ follow from Proposition~\ref{prop:maximal} and reflection. In what follows take discriminant 54 and $k\ge2$, allowing unrestricted dimension when computing $F_\ast$.

\paragraph{Configurations confined to a line of heights.}
If both $C$ and $A$ occur, the selection must be maximal within one of the four copies counted by $P$ in Section~\ref{sec:sim}. In each copy eight maximal selections use only $C$, and eight use only $A$. All have size nine. The mixed selections are strongly maximal and contribute $4(P-16z^9)/2$.

Suppose only one vertex type $s$ occurs and there are no $C$ or $W$ projections. Maximality requires all nine points. On each line of class $s$ the three signs must be constant. Otherwise a $C$ at the point with the minority sign can be added, by the second row of Lemma~\ref{lem:allpairs}. Conversely, constant signs on each line preclude every $C$. The two globally constant choices permit another vertex type in a plane of heights. The other six choices preclude every other type, since its height would have prescribed nonzero inner products of the same sign with two opposite vectors. These selections contribute $4\cdot6z^9/2$. The sum is $L(z)$.

\paragraph{Tetrahedral heights with a vertex present.}
For $k\ge3$ all locally admissible additions in~\eqref{eq:tet} are possible. At one point the maximal choices are all four vertices, a vertex with the complementary triangle, two vertices with the remaining edge, or the three edges of a star. Indeed, a pairwise intersecting triple of edges is a triangle or a star, and a triangle alone admits the fourth vertex. This gives five choices of size four and ten of size three. The choices at the nine points are independent. We must remove the $4^9$ selections consisting entirely of stars, which contain no vertex. This gives $T(z)$. Every remaining choice is strongly maximal. In particular it contains either two vertex types or a vertex and an edge, precluding any $C$.

For $k=2$ fix a vertex type $s$. Two distinct pairs of opposite edges would require orthogonal unit vectors whose squared inner products with the unit direction of $g_s$ sum to $2/3$, impossible in the plane. If a pair occurs, its edge containing $s$ specifies a second vertex $t$. Indeed the two directions $g_s$ and $g_s+g_t$ span a plane containing $g_t$ and no third tetrahedral vertex. If two vertex types $s,t$ occur first, the only edge heights in their plane are $\pm(g_s+g_t)$, since any three tetrahedral vertices are independent. Thus a maximal choice containing a vertex, apart from those counted by $L$, uses a fixed unordered pair $s,t$. At each point the maximal choices are the edge $\{s,t\}$ alone or the two vertices together with their complementary edge. The latter choice must occur somewhere. This gives $6((z+z^3)^9-z^9)$. The coefficient of $z^{27}$ is six.

\paragraph{No vertex present.}
First require maximality within the $C,W$ projections. If the $C$ direction occurs, its nine signs give $2^8$ choices up to reversal. In one opposite edge pair, rank one gives $2^9$ choices of one edge at each point. In rank two the adjusted heights occupy two or three directions in an equilateral triple. Every point must use both edges, since a missing one can be added in the same plane. There are $6^9$ assignments of two distinct directions to the ordered edges at the nine points. Permuting the three directions acts freely, since at least two occur, giving $6^8$ classes. These counts multiply over the orthogonal factors.

A rank-one edge pair can be enlarged to rank two in one further dimension by adding a missing edge at an angle of $120^\circ$ in the adjusted convention. One can also start an unused factor in a new direction. Hence the rank must be $j=\min(k,7)$, and the number of lines added is $9j$. Conversely every such selection is maximal among $C,W$ projections. This accounts for $b_jz^{9j}$ before testing vertices.

A $C$ together with any edge, or a rank-two edge pair, precludes every vertex by Lemma~\ref{lem:allpairs} and the Cauchy inequality used in Section~\ref{sec:threeheights}. Two rank-one edge pairs in a plane also preclude one, by the squared inner product test above. The sole remaining possibility is $k=3$ with three rank-one edge pairs. Their three orthogonal directions can be identified with the three opposite pairs of edge heights in~\eqref{eq:tet}, using either orientation of each axis. At each point the three chosen edges are a star or a triangle. A vertex can be added exactly at a triangle. Thus $8^9$ choices are replaced by $4^9$. With unrestricted dimension all four factors must be filled to rank seven in total, giving $b_7=2^8\,6^{24}$. This proves the formulas.
\end{proof}

\subsection{Allowing isometries of the original system}\label{sec:pairs}

We finally count pairs $(X,Y)$ up to a simultaneous isometry, where $|X|=57$ and $Y$ is as large as possible among extensions of such systems in the given dimension. Here $X$ must span an $18$-space. The subset $X$ is distinguished, but an isometry may permute its lines. This changes even the count in dimension 20.

\begin{samepage}
\begin{theorem}\label{th:flags}
Let $d\ge20$. Among equiangular systems in $\RR^d$ containing a distinguished set of $57$ lines spanning an $18$-space, the maximum size and the number of isometry classes of maximizing pairs are given below.
\begin{center}\normalfont
\begin{tabular}{@{}crr@{}}
\toprule
$d$&$|Y|$&Classes of pairs\\
\midrule
20&84&64\\
21&93&$18\,519\,600$\\
22&93&$105\,618\,953\,173\,040$\\
23&102&$64\,834\,262\,205\,536\,256$\\
24&111&$55\,444\,734\,973\,089\,921\,024$\\
$\ge25$&120&$11\,501\,279\,977\,342\,538\,833\,920$\\
\bottomrule
\end{tabular}
\end{center}
\end{theorem}
\end{samepage}

\begin{proof}
By Theorem~\ref{th:ext} only discriminant 54 occurs. We first relate the coordinates of Sections~\ref{sec:forget} and~\ref{sec:higher}. In~\eqref{eq:non} write $M_p$ for the point mean previously denoted by $A_i$ and normalize the point to $M_p+h_p$. In the block notation, $T'_{ia}$ uses the selected singleton, so
\[
 M_p=T'_{ia}-h_p+F-f_i,\qquad
 F=\tfrac16\sum_p M_p,\qquad C_p=M_p-F-h_p .
\]
If $\ell$ is the line of class $s$ containing $p$, then
\[
                    Q_{p,s}=2F-\tfrac23\sum_{q\in\ell}M_q .
\]
For a row the three simplex means sum to zero. For a nonrow line use $T_{ia}+T'_{ia}=-3E_{ia}$ and the fact that the line meets each block once. Thus every affine permutation of the points acts on~\eqref{eq:alltypes} just by permuting indices. An overall reversal does not affect the height Gram matrix. By Section~\ref{sec:forget} we can count the pairs by acting simultaneously on the twelve parities and the extension data with $\operatorname{AGL}(2,3)$.

Only the following elements have nonzero fixed counts on the parities. We give their cycle types on points and parallel classes, and the numbers $w$ of fixed parity words.
\[
\begin{array}{c|rrrc}
 &\text{multiplicity}&\text{points}&\text{classes}&w\\\hline
 I&1&1^9&1^4&4096\\
 T&8&3^3&1^4&64\\
 U&24&1^3 3^2&1\,3&64\\
 V&48&3^3&1\,3&16
\end{array}
\]
Indeed a linear part with eigenvalue $-1$ induces $k\mapsto -k+b$ on the levels of a linear form. Its fixed level has negative sign. For irreducible linear part, a power acts by $-I$ since its eigenvalues lie in $\mathbb F_9^\times$ and have order four or eight. This also rules out fixed words. The remaining linear parts are the identity and eight nonidentity unipotents. For the latter, the image and kernel of the deviation from the identity are the same line, with four choices of line and two nonzero maps from the quotient. Three translations give fixed points (row $U$) and six do not (row $V$). All nonidentity maps in the table have order three. Each cycle of lines consequently permits two signs. A translation fixes three lines, as does a map in row $U$, while a map in row $V$ fixes none. This proves the table.

In dimension 20 the extension selects an unordered pair of parallel classes. Only rows $I,T$ fix such pairs, and both fix all six. Thus the count is $6(4096+8\cdot64)/432=64$. In dimension 21 each point takes one of five choices, all four vertices or a single vertex with its complementary triangle. For a point cycle of length $l$ and a permutation $\pi$ of the four classes, the number of choices on that cycle is $1+|\operatorname{Fix}(\pi^l)|$. The products in the four rows are $5^9,125,200,125$. Weighting by the multiplicity and $w$ and dividing by 432 gives $18\,519\,600$.

For dimensions at least 22 let $j=\min(d-18,7)$. To count maximum extensions without vertices, take the coefficient of $t^j$ in the following polynomials:
\begin{align*}
 B_I&=(1+2^8t)(1+2^9t+6^8t^2)^3,\\
 B_T&=(1+4t)(1+8t+108t^2)^3,\\
 B_U&=(1+16t)(1+2^9t^3+6^8t^6),\\
 B_V&=(1+4t)(1+2^9t^3+6^8t^6).
\end{align*}
The $C$ signs are constant on point cycles up to global reversal, since an odd-order map cannot interchange a word and its negative. Rows $U,V$ cycle the three opposite edge pairs. Data on one of them determine the other two, with no condition after three steps. In row $T$ the three pairs are fixed separately. A rank-one pair admits $2^3$ invariant choices. In rank two a translation may act on the three height directions by the identity or either three-cycle. For each action one chooses an ordered pair of different directions on each of the three point cycles and propagates it. The permutation is unique for any fixed assignment since at least two directions occur. Dividing by the six relabelings gives $3\cdot6^3/6=108$.

The required contribution is therefore
\[
 [t^j]\,\frac{4096B_I+512B_T+1536B_U+768B_V}{432}.
\]
At $d=22$ the tetrahedral selections of dimension 21 also attain the bound, so we add their $18\,519\,600$ classes once. These contributions are disjoint since the affine action preserves the projection types. This gives the remaining entries.
\end{proof}
\section{Further questions}
Theorem~\ref{th:flags} distinguishes an original system $X$ in each extension $Y$. What happens if we forget $X$? In particular, must two $57$-line subsets of a $120$-line extension, each spanning an $18$-space, lie in the same orbit of its isometry group? The answer would decide whether the last row of Theorem~\ref{th:flags} also counts the underlying extensions.

\section*{Data and code availability}
The seven verification programs, data, reference outputs and reproduction guide are available in version 1.1 of the Zenodo archive~\cite{SZdata} at \href{https://doi.org/10.5281/zenodo.25176080}{doi:10.5281/zenodo.25176080}. Running \code{run\_all.py} checks the file digests, repeats the calculations and compares the results. The orbit computation uses the reduced symmetric count from~\cite[Table 2]{MW}. A second implementation checks the six nonidentity terms in the edge table. The archive includes Seidel matrices for the sixteen exceptional classes and for extensions in dimensions 19 through 25. The latter are checked by exact Gram matrix calculations. The programs use integer or rational arithmetic and the Python standard library. The marked section inventories and local bounds in Section~\ref{sec:cut} come from~\cite{DLY,S}. Supplementary Sections S1--S8 give details of the finite checks and the matrix conventions.

\section*{Declaration of generative AI and AI-assisted technologies}
OpenAI ChatGPT and Codex assisted with literature searches, development and testing of mathematical arguments, preparation of verification code, and manuscript writing and editing. The authors take responsibility for the mathematical arguments, computations and text.

\clearpage
\newgeometry{margin=23mm,top=23mm,bottom=23mm,headheight=15pt,headsep=9mm,footskip=12mm}
\definecolor{navy}{HTML}{14354B}
\definecolor{teal}{HTML}{00635E}
\definecolor{rulegrey}{HTML}{A8C2C6}
\definecolor{faint}{HTML}{F0F6F6}

\pagestyle{fancy}\fancyhf{}
\fancyhead[L]{\small\sffamily\color{navy}EQUIANGULAR LINES \enspace / \enspace DIMENSION 18}
\fancyhead[R]{\small\sffamily\color{teal}\running}
\fancyfoot[L]{\small\color{navy}\sffamily\bottomlabel}
\fancyfoot[R]{\color{navy}\sffamily\folio}
\renewcommand{\headrule}{\color{rulegrey}\hrule height 0.5pt}
\renewcommand{\footrulewidth}{0pt}
\setlength{\parskip}{5pt}
\setlength{\parindent}{0pt}
\setlength{\abovedisplayskip}{6pt}
\setlength{\belowdisplayskip}{6pt}
\setlength{\tabcolsep}{6pt}
\renewcommand{\arraystretch}{1.15}
\emergencystretch=1.8em
\raggedbottom
\newcommand{\paper}{Classification and enumeration of maximum sets of equiangular lines in dimension 18}
\newcommand{\heading}[2]{\par\noindent{\sffamily\bfseries\color{teal}\small #1}\par\vspace{-1pt}{\sffamily\bfseries\color{navy}\LARGE #2\par}\vspace{1pt}}
\newcommand{\sheading}[1]{\par\addvspace{5pt}{\sffamily\bfseries\color{navy}\large #1\par}\nobreak\vspace{-2pt}}
\newcommand{\sfile}[1]{{\ttfamily\small\detokenize{#1}}}
\newcommand{\callout}[1]{\par\begingroup\setlength{\fboxsep}{8pt}\noindent\colorbox{faint}{\begin{minipage}{\dimexpr\linewidth-2\fboxsep\relax}\color{navy}#1\end{minipage}}\endgroup\par}
\newcommand{\tlabel}[1]{\par\noindent{\small\sffamily\bfseries\color{teal}#1}\par\nobreak\vspace{-3pt}}
\newcommand{\F}{\mathbb F_3}
\newcommand{\Tr}{\operatorname{tr}}
\newcommand{\AGL}{\operatorname{AGL}}
\newcommand{\docintro}{\textit{\paper}\par}
\newcolumntype{Y}{>{\raggedright\arraybackslash}X}
\newcommand{\running}{SUPPLEMENTARY MATERIAL}
\newcommand{\bottomlabel}{Maximum sets of equiangular lines in dimension 18}
\newcommand{\folio}{\thepage}
\pdfbookmark[1]{Supplementary material}{SM}
\pdfbookmark[2]{Supplement S1}{SS1}
\heading{SUPPLEMENTARY MATERIAL}{Computations and matrix data}
Numbered results refer to the main text. All file names refer to the \href{https://doi.org/10.5281/zenodo.25176080}{Zenodo reproducibility package, version 1.1} (\href{https://doi.org/10.5281/zenodo.25176080}{doi:10.5281/zenodo.25176080}). Sections S7--S8 give the higher-dimensional extension checks.

\sheading{S1 \enspace Local identities and switching lattices}
\textbf{Two zero colors in Lemma 9.}
Index the six coordinates by unordered pairs of a four-set. Let $e_{ij}$ be a coordinate vector and use the forms
\[
 u_{ij}=\sum_{\ell\ne j}e_{j\ell}-e_{k\ell'},\qquad
                  \{k,\ell'\}=\{1,2,3,4\}\setminus\{i,j\}.
\]
Thus $u_{ij}\cdot x=2b_{ij}$ in the paper. For every $i$, $\sum_{j\ne i}u_{ij}=\mathbf 1$. For $i$ in a fixed pair $\{c,d\}$ the six forms have rank five. Their nullspace has generator $x$ with $x_{cd}=3$, $x_{ab}=1$ and the four mixed entries $-1$, where $a,b$ are the other two colors. At either of those colors the sorted evaluations of the three forms are $-4,2,2$. The calculation in \sfile{verify_sections.py} checks all six choices of the pair by rational row reduction.

\textbf{The two $A_4^6$ inventories in Section 5.2.}
The calculation starts from the 125 triples $(a,b,c)$ over $\mathbb F_5$. Evaluate $aj^2+bj+c$ at $j=0,\ldots,4$ and append $a$. For a word $x$ with entries in $\{0,\ldots,4\}$ use $D(x)=\sum_jx_j(5-x_j)$. Requiring $D=20$ both for the word and for the partner indexed by $(-a,1-b,-c)$ leaves 45 triples. The partner involution has 22 pairs and one fixed triple $(0,3,0)$.

\tlabel{TABLE S1 \enspace Nonempty cells after the coordinate restrictions}
\begin{tabularx}{\linewidth}{@{}lYrr@{}}
\toprule
Case & Cell indices in the order of the supplied list & Cells & Mean rank\\
\midrule
$L_2^+$ & $1,5,6,11,13,17$ &6&2\\
$L_2^-$ & $2,3,8,9,12,15,20,21$&8&3\\
\bottomrule
\end{tabularx}
For $L_2^-$, the first three columns of rows $2,3,21$ in the displayed mean table of the paper have determinant $D_{\rm minor}$. In the indicated order,
\[
 D_{\rm minor}=\det\begin{pmatrix}24&12&0\\24&-12&-8\\48&-12&-24\end{pmatrix}=6912 .
\]

\textbf{Determinant check for Section 9.}
The code removes one coordinate from each zero-sum factor. The lattice metric then contributes $10^2\cdot2$ in the edge example and $6^3\cdot2^4$ in the Latin examples. If $d$ is the absolute determinant after integer row reduction at scale $s$, the Gram determinant is $d^2$ times this metric factor divided by $s^{38}$. The outputs at scales $10,6,6$ are respectively $2,54,6$.

\newpage
\pdfbookmark[2]{Supplement S2}{SS2}
\heading{S2 \enspace / \enspace PROPOSITIONS 15 AND 17}{Feasible projections and maximal extensions}
The graph calculation independently checks the proof for a fixed embedded Latin system. It counts sets of additional lines before any quotient by isometries. The uniformity of the two examples within their respective lattice types is established in Proposition 15.

\sheading{Integer coordinates}
The first system uses $i+j+k=0$ in $\mathbb Z/6\mathbb Z$. Each block uses triples $012,045,135,234$ at the negative sign and $013,025,124$ at the positive sign. The second system exchanges symbols 0 and 1 only in the first coordinate of the 36 Latin entries. The switching discriminants are 54 and 6, respectively.

The program multiplies every coordinate by six. In the final four coordinates it stores $6f_j$ as a scalar 3 of weight two. Write $D(u,v)$ for the resulting inner product, so $D(6x,6y)=36\langle x,y\rangle$. At shift $t$, block $i$ has the form
\[
 6m_i-k_i\mathbf1+2t(0,1,-1,0,1,-1),\qquad
 \sum_j m_{ij}=k_i,\qquad 0\le k_i\le5.
\]
Try $m_{ij}\in\{-1,0,1,2\}$ and $z_i\in\{-2,-1,0,1,2\}$ with tail $(3z_1+2t,3z_2+2t,3z_3+2t,3)$. Impose the class congruences of Proposition 15 and $Q=D(u,u)<108$. Retain $u$ if $D(u,6x_i)\in\{0,36\}$ for each of the 57 affine representatives.

\tlabel{TABLE S2 \enspace Candidates before and after the 57 tests for discriminant 54}
\begin{tabular*}{\linewidth}{@{\extracolsep{\fill}}lrrrr@{}}
\toprule
Shift & $Q=90$ before & After & $Q=84$ before& After\\
\midrule
$0$&120&36&0&0\\
$+1$&126&27&54&54\\
$-1$&126&27&54&54\\
\bottomrule
\end{tabular*}

\sheading{Counting maximal cliques}
Candidates at different heights cannot occur together. At a common $Q$ join distinct $u,v$ if $D(u,v)+108-Q$ is 0 or 36. With the positive height convention the vertices are individual new lines. The pivoted Bron--Kerbosch recursion~\cite{BK} enumerates maximal cliques. At discriminant 6 only the unshifted candidates occur.

\tlabel{TABLE S3 \enspace Maximal cliques by number of new lines}
\begin{tabular*}{\linewidth}{@{\extracolsep{\fill}}lrrrr@{}}
\toprule
Case & 9 & 10 & 11 & 12\\
\midrule
Discriminant 6, $Q=90$ &64&864&3888&5832\\
Discriminant 54, $Q=90$ &226&3456&15552&23328\\
Discriminant 54, $Q=84$ &3072&0&0&0\\
\bottomrule
\end{tabular*}
In particular, the two heights give $226+3072=3298$ maximal extensions to 66 lines for discriminant 54. As a check, the three rows are the coefficients of $P(z)$, $4P(z)-30z^9$ and $6\cdot2^9z^9$, respectively, with $P(z)=(4z^3+18z^4)^3$.

\newpage
\pdfbookmark[2]{Supplement S3}{SS3}
\heading{S3 \enspace / \enspace THEOREM 2, EDGE FAMILY}{Counting fixed symmetric squares}
A proper coloring of $K_{10}$ from a palette of ten colors gives a symmetric Latin square when the missing color at each vertex is put on its diagonal. After fixing the twelve palette partitions, the remaining palette action is the copy of $S_4$ in Section 11.1. The orbit average must therefore use vertex permutations and these 24 palette permutations.

\sheading{Independent calculation on the 55 positions}
Write $P$ for the cycle type on vertices and $Q$ for the cycle type on colors. A color is an involution on ten points. Its transpositions occupy the matching edges and its fixed points occupy the remaining loops. For cycle length $h$, let $\sigma$ be the chosen vertex permutation. Starting with each of the 9496 involutions $M$, form
\[
              B=M\cup\sigma M\cup\cdots\cup\sigma^{h-1}M .
\]
Discard the choice unless the $h$ sets are disjoint and $\sigma^hM=M$. Keep the multiplicity of each union. The main program stores unions by position orbits. The second implementation, \sfile{edge_audit.py}, represents each union by a 55-bit mask, one bit per unordered position including loops. It joins partial unions by complementation in the full mask.

\tlabel{TABLE S4 \enspace Six nonidentity terms checked by both implementations}
\begin{tabular*}{\linewidth}{@{\extracolsep{\fill}}llrrr@{}}
\toprule
$Q$ & $P$ & Palette multiplicity & Vertex multiplicity & Fixed squares\\
\midrule
$1^{10}$ & $2^5$ &1&945&$1\,627\,560\,345\,600$\\
$2^4 1^2$ & $2^5$ &9&945&$2\,548\,039\,680$\\
$2^4 1^2$ & $2^4 1^2$ &9&4725&$2\,651\,848\,704$\\
$3^3 1$ & $3^3 1$ &8&22400&$4\,024\,080$\\
$4^2 1^2$ & $4^2 2$ &6&56700&$102\,400$\\
$4^2 1^2$ & $4^2 1^2$ &6&56700&$258\,048$\\
\bottomrule
\end{tabular*}
For the first row the main calculation pairs disjoint edges of the doubled $K_5$ in $14\,016$ ways and multiplies by $10!\,2^5$. The independent check partitions the original cells using invariant involutions. It chooses the first uncovered position at each step and multiplies the unlabelled partition count by $10!$.

\sheading{The external term and the average}
For the identity pair the input is the count of reduced symmetric Latin squares from Table 2 of McKay and Wanless~\cite{MW}. Restoring all symbol permutations gives
\[
       130\,025\,295\,912\,960\cdot 10!=471\,835\,793\,808\,949\,248\,000.
\]
Adding the six terms of Table S4, each weighted by both multiplicities, gives
\[
 N_E=\frac{471\,837\,467\,138\,159\,001\,600}{24\cdot10!}
                         =5\,417\,739\,876\,568 .
\]
The restriction to the displayed nonzero cycle types is justified in Section 11.1. The second implementation checks only the six nonidentity entries.

\newpage
\pdfbookmark[2]{Supplement S4}{SS4}
\heading{S4 \enspace / \enspace THEOREM 2, LATIN FAMILY}{From Latin presentations to isometry classes}
The data comprise a Latin square of order six and one signed seven-set for each of three blocks. The coordinate group $G$ has order $720^3\cdot6\cdot8$. Its orbits count presentations. The passage to geometric classes takes a separate step for switching discriminant 54.

\sheading{Fixed presentations}
In one block there are $30\cdot2\cdot2\cdot2^3=960$ signed seven-sets. The factors count star systems, signs of the four stars, orientations of the cycle on the three opposite edge pairs, and singleton choices. For a block cycle of length $h$ and a return type $P$ on its six symbols there are $720^{h-1}w(P)$ realizations, where $w(P)$ denotes the size of the conjugacy class in $S_6$.

Let $I=1^6$ and $T=3^2$. The weight $w$ below includes placements of the return types. The factor $C$ sums the products of fixed seven-set counts over the eight tail sign choices. The last column counts invariant Latin squares. The column $m$ is the number of block permutations of the specified type.

\tlabel{TABLE S5 \enspace Nonzero summands in the presentation average}
\begin{tabular*}{\linewidth}{@{\extracolsep{\fill}}llrrrr@{}}
\toprule
Block type&Returns&$m$&$w$&$C$&$L_0$\\
\midrule
$1^3$& $I,I,I$ &1&1&884736000&812851200\\
$1^3$& $I,T,T$ &1&4800&2211840&25920\\
$1^3$& $T,T,T$ &1&64000&110592&648\\
$3$& $I$ &2&518400&3840&2880\\
\bottomrule
\end{tabular*}

For a nonidentity action a triple covers one labeled pair of each of the three coordinate types. Of the orbits on $6^3$ triples discard any that repeat a pair internally. An invariant Latin square is an exact cover of the $3\cdot6^2=108$ labeled pairs by the remaining orbits. Orbits with the same covered pairs contribute with multiplicity. For the identity action direct row enumeration with first row and column fixed gives $9408\cdot6!\cdot5!$ Latin squares. These calculations yield
\[
 N_{\rm pres}
 =\frac{\sum m w C L_0}{720^3\cdot6\cdot8}
 =\frac{719\,449\,960\,218\,624\,000}{17\,915\,904\,000}=40\,157\,056.
\]

\sheading{The correction for one parallel class}
Let $A=\AGL(2,3)$ and let $H$ preserve the parallel class of rows. The fixed counts $0,16,64,4096$ occur with frequencies $(351,48,32,1)$ in $A$ and $(81,12,14,1)$ in $H$. In the exceptional part of the count, Burnside's lemma gives
\[
 \frac{48\cdot16+32\cdot64+4096}{432}=16,\qquad
 \frac{12\cdot16+14\cdot64+4096}{108}=48.
\]
The full count in family (L) is therefore $40\,157\,056-48+16=40\,157\,024$. Adding $N_E$ gives $5\,417\,780\,033\,592$. Table S6 checks this adjustment by direct orbit partition.

\newpage
\pdfbookmark[2]{Supplement S5}{SS5}
\heading{S5 \enspace / \enspace SECTION 11.3}{The sixteen exceptional representatives}
The nine normalized point signs leave twelve line parities. Order the points $(r,j)$ lexicographically over $\{0,1,2\}$. First take the nine forms $j-mr-k$ in lexicographic order of $(m,k)$, then $r-k$ in order of $k$. Each form is evaluated in $\F$ and lifted to $0,1,-1$. A sign in a word is the product of the three binary coordinates on that line. Negating a form and its parity together only changes the choice of representatives.

For each word $v$ in Table S6 the direct check applies all 432 affine transformations, keeping track of the signs induced on the twelve forms. The subgroup $H$ consists of the 108 maps whose first output coordinate is independent of $j$. The last column records the sizes of the disjoint $H$-orbits inside the full $A$-orbit. The stabilizer is taken in $A$ for the normalized parity word.

\tlabel{TABLE S6 \enspace The full orbit partition and its row-preserving refinement}
{\small
\begin{tabular*}{\linewidth}{@{\extracolsep{\fill}}clrrrl@{}}
\toprule
ID&Word $v$&$|Av|$&$|A_v|$&\# $H$-orbits&Sizes of $H$-orbits\\
\midrule
01 & \texttt{------------} & 16 & 27 & 2 & $4+12$ \\
02 & \texttt{-----------+} & 48 & 9 & 2 & $12+36$ \\
03 & \texttt{--------+---} & 144 & 3 & 4 & $36+36+36+36$ \\
04 & \texttt{--------+--+} & 432 & 1 & 4 & $108+108+108+108$ \\
05 & \texttt{-------++--+} & 432 & 1 & 4 & $108+108+108+108$ \\
06 & \texttt{-----+--+--+} & 432 & 1 & 4 & $108+108+108+108$ \\
07 & \texttt{-----+--+-+-} & 432 & 1 & 4 & $108+108+108+108$ \\
08 & \texttt{-----+--+-++} & 432 & 1 & 4 & $108+108+108+108$ \\
09 & \texttt{-----+-++-++} & 144 & 3 & 2 & $36+108$ \\
10 & \texttt{-----+-+++-+} & 144 & 3 & 2 & $36+108$ \\
11 & \texttt{-----+-++++-} & 144 & 3 & 2 & $36+108$ \\
12 & \texttt{--+--+--+--+} & 144 & 3 & 2 & $36+108$ \\
13 & \texttt{--+--+--+-+-} & 144 & 3 & 2 & $36+108$ \\
14 & \texttt{--+--+--+-++} & 144 & 3 & 2 & $36+108$ \\
15 & \texttt{--+--+-+---+} & 432 & 1 & 4 & $108+108+108+108$ \\
16 & \texttt{--+--+-++--+} & 432 & 1 & 4 & $108+108+108+108$ \\
\midrule
&Total&4096&&48&\\
\bottomrule
\end{tabular*}}

\sheading{How to verify the partition}
Form $Av$ explicitly. Repeatedly take the least remaining word in the order $- < +$, remove its entire $H$-orbit and record the number removed. For example, orbit 09 separates into two parts of sizes 36 and 108. Orbit 03 has the same size and stabilizer order but separates into four parts of size 36. Thus dividing every orbit size by one common factor would give the wrong correction.

The sixteen full orbits are pairwise disjoint and have total size $16+48+7\cdot144+7\cdot432=4096=2^{12}$. The forty-eight marked orbits have sizes $4,12,36,108$ with multiplicities $1,2,11,34$, respectively. The archive gives the complete table in \sfile{data/orbit_split.tsv}. Each ID also selects one matrix in \sfile{data/seidel/}.

\newpage
\pdfbookmark[2]{Supplement S6}{SS6}
\heading{S6 \enspace / \enspace COROLLARY 19}{Matrix reconstruction and spectral checks}

\sheading{Reconstructing a representative from its parity word}
Order the nine point vectors first. For each line $L$ in the order of S5 list its four sign triples of prescribed parity lexicographically with $-1$ before $1$. Extend each triple by zero off $L$ to get a vector $z$ indexed by the nine points. Write $s_L$ for the signed lift of the corresponding form. For the Gram matrix $B$ of the 57 representatives of squared norm five the blocks are
\begin{align*}
 B_{ij}&=1+4\delta_{ij},\\
 B_{i,(L,z)}&=s_L(i)+z_i,\\
 B_{(L,z),(M,w)}&=\tfrac13 s_L^{\mathsf T}s_M+z^{\mathsf T}w .
\end{align*}
These formulas follow from the mean and sign coordinates in Section 8.2. The file \sfile{S01.csv}, for example, is $S=B-5I$ for the first row of Table S6. Its strict lower triangle is the 1596-character string in the corresponding row of \sfile{exceptional.tsv}, read in row order.

\sheading{An independent polynomial test}
For each $S$ the catalogue lists the coefficients obtained by Newton's identities after omitting $x^{39}$ from the Gram characteristic polynomial. As a second check the archive tests the matrix identity and traces
\begin{align*}
 B(B-14I)(B-18I)(B^2-29B+192I)&=0,\\
 (\Tr B,\Tr B^2,\Tr B^3)&=(285,4617,76293).
\end{align*}
Since $B$ is symmetric, its eigenvalues belong to the indicated set of roots. The two roots of the irreducible quadratic have the same multiplicity $c$ over the rationals. If $a,b$ are the multiplicities of 14 and 18, the traces give
\[
 \begin{pmatrix}14&18&29\\196&324&457\\2744&5832&7685\end{pmatrix}
 \begin{pmatrix}a\\ b\\ c\end{pmatrix}
 =\begin{pmatrix}285\\4617\\76293\end{pmatrix}.
\]
The unique solution is $(8,8,1)$. Thus each Gram matrix has rank 18, is positive semidefinite and has characteristic polynomial $x^{39}(x-14)^8(x-18)^8(x^2-29x+192)$. The spectrum alone does not distinguish the sixteen orbits.

\sheading{Inputs and scope}
{\small
The checks address finite computations and selected identities. The proof of exhaustion uses the marked sections and bounds in~\cite{DLY,S}. The symmetric-square identity contribution uses~\cite[Table 2]{MW}, and the two Latin spectra are given in~\cite[Corollary 6.3]{MSY}. The code and all matrices are available in~\cite{SZdata}.
}
\newpage
\pdfbookmark[2]{Supplement S7}{SS7}
\heading{S7 \enspace / \enspace THEOREM 4 AND LEMMA 20}{Seven extension matrices}
The files \sfile{data/extensions/X19.csv} through \sfile{X25.csv} give explicit Seidel matrices of maximum extensions of a fixed discriminant-$54$ system in dimensions $19$ through $25$. All use the first example of Section S2. The leading $57$ rows and columns agree in all seven files. These matrices use the order of the example, independently of the canonical order in Section S5.

\sheading{Conventions and construction}
Write $S$ for the matrix in a file. Its diagonal is zero and its off-diagonal entries are $\pm1$. The Gram matrix of representatives of squared norm five is $5I+S$. The calculation in \sfile{higher_extensions.py} works with the centered representatives of the paper multiplied by six, so its Gram matrix is $18(5I+S)$.

Use the notation of Section 12 of the paper, with $s=0,1,2$ for slopes and $s=3$ for the rows. The new projections are listed below. In rows $22$--$25$, take all nine $C_p$ and use $r_s$ height dimensions for the pair of edges $\{s,3\}$ and $R\setminus\{s,3\}$. A value $r_s=1$ takes the first edge at every point. A value $r_s=2$ takes both.
\tlabel{TABLE S7 \enspace Construction and verification of the seven matrices}
\begin{tabularx}{\linewidth}{@{}ccYrr@{}}
\toprule
File & Dimension & Choice of projections & Lines & Rank\\
\midrule
\sfile{X19.csv}&19&One $C_{i0}$ and all three $D_{ia}$ in each block&69&19\\
\sfile{X20.csv}&20&Vertices $0,1$ and edge $\{2,3\}$ at every point&84&20\\
\sfile{X21.csv}&21&All four vertices at every point&93&21\\
\sfile{X22.csv}&22&All $C_p$ and $(r_0,r_1,r_2)=(1,1,1)$&93&22\\
\sfile{X23.csv}&23&All $C_p$ and $(r_0,r_1,r_2)=(2,1,1)$&102&23\\
\sfile{X24.csv}&24&All $C_p$ and $(r_0,r_1,r_2)=(2,2,1)$&111&24\\
\sfile{X25.csv}&25&All $C_p$ and $(r_0,r_1,r_2)=(2,2,2)$&120&25\\
\bottomrule
\end{tabularx}

\sheading{Verifying the heights}
For dimension 19 use a common height of square 18 in scaled units and reverse its sign on $D_{i0}$. In dimensions 20 and 21 the tetrahedron has Gram matrix $24I_4-6J_4$. In the other four files the $C$ height has square 18 and each active pair of edge heights has Gram matrix $\left(\begin{smallmatrix}24&12\\12&24\end{smallmatrix}\right)$ or its leading entry. Different factors are orthogonal.

\sheading{Exact tests}
The program compares the signed projection list against the dual enumeration, excludes repetitions and tests all $\binom{99}{2}=4851$ pairs in Lemma 20. For each matrix it checks every diagonal and off-diagonal entry of the scaled Gram matrix. Rational elimination counts the positive pivots. A zero pivot is accepted only when the remainder of its row vanishes. These tests establish the ranks and positive semidefiniteness of the examples. The upper bounds are proved in the paper.

\newpage
\pdfbookmark[2]{Supplement S8}{SS8}
\heading{S8 \enspace / \enspace THEOREMS 21 AND 22}{Which objects are counted?}
Two different equivalence relations occur in the extension formulas. In Theorem 21 the original space is fixed pointwise. In Theorem 22 the original set can be permuted, and one counts the pair $(X,Y)$ up to a common isometry. In both cases the distinguished subset $X$ remains part of the data.

\sheading{A check of strong maximality in rank one}
Of the 226 maximal selections of nine new lines with $36y^2=90$ in Table S3, exactly 216 remain maximal in arbitrary dimension. The remaining ten consist of the two constant $C$ choices and the two constant choices in each of the four vertex types. To test this without classifying the signs, write $x_i$ for the scaled, centered signed projections with common height $h$. For any new scaled, centered projection $u$ the inner product $t$ of its height with $h$ must lie in
\[
  \bigcap_i\big(\{-18,18\}-\langle u,x_i\rangle\big)
  \quad\text{and satisfy}\quad
  t^2\le18(90-\langle u,u\rangle).
\]
These conditions suffice when one more perpendicular direction is available. The independent clique calculation tests this intersection for every candidate and every maximal selection at that height. After dividing by reflection it gives $108,1728,7776,11664$ strongly maximal extensions of total sizes $66,67,68,69$, respectively.

\sheading{Local choices in the tetrahedral case}
The calculation checks all $2^{10}$ subsets of four vertices and six edges at a point. The maximal sets have the following distribution.
\tlabel{TABLE S8 \enspace Local maximal choices before taking affine orbits}
\begin{tabularx}{\linewidth}{@{}ccYr@{}}
\toprule
Vertices&Edges&Shape&Choices\\
\midrule
0&3&The three edges at one vertex&4\\
1&3&A vertex and the triangle on the other three&4\\
2&1&Two vertices and their complementary edge&6\\
4&0&All four vertices&1\\
\bottomrule
\end{tabularx}

\sheading{A separate calculation for pairs}
The program visits all 432 affine maps. For each map it computes the signed line cycles and the permutation of the three pairs of opposite edges. In a cycle of $l$ edge pairs, the return map on the points is the $l$th power $p$ of the original point permutation. For a rank-two assignment the number of invariant choices up to relabeling the three directions is
\[
  \frac{1}{6}\sum_{\sigma\in S_3}\prod_{D\text{ cycle of }p}
  n_D(\sigma)\big(n_D(\sigma)-1\big),\qquad
  n_D(\sigma)=|\operatorname{Fix}(\sigma^{|D|})|.
\]
Indeed the two ordered edges need different directions at a representative point of each cycle. Propagation determines the rest. This calculation recovers the six counts in Theorem 22 without entering the four fixed polynomials from its proof.
\end{document}